\documentclass[a4paper, reqno, 10pt]{amsart}

\usepackage[usenames,dvipsnames]{color}
\usepackage{amsthm,amsfonts,amssymb,amsmath,amsxtra, array}
\usepackage[all]{xy}
\usepackage{xr-hyper}
\usepackage{dynkin-diagrams}
\usepackage{verbatim}
\usepackage{etex, tikz-cd, epic}
\usepackage{mathrsfs}
\usepackage{bbm}
\usepackage{BOONDOX-calo}
\usepackage{float}
\restylefloat{table}
\usepackage{MnSymbol}
\usepackage{soul}

\RequirePackage{xspace}
\RequirePackage{etoolbox}
\RequirePackage{varwidth}
\RequirePackage[shortlabels]{enumitem}
\RequirePackage{mathtools}
\RequirePackage{longtable}

\def\D{\Delta}

\def\s{\sigma}
\def\t{\tau}

\def\x{\xi}
\def\i{^{-1}}

\def\<{\langle}
\def\>{\rangle}

\newcommand{\fkp}{\ensuremath{\mathfrak{p}}\xspace}

\newcommand{\fks}{\ensuremath{\mathfrak{s}}\xspace}
\newcommand{\fkt}{\ensuremath{\mathfrak{t}}\xspace}

\newcommand{\fkO}{\ensuremath{\mathfrak{O}}\xspace}

\newcommand{\heart}{{\heartsuit}}

\newcommand{\BC}{\ensuremath{\mathbb {C}}\xspace}

\newcommand{{\BG}}{\ensuremath{\mathbb {G}}\xspace}

\newcommand{{\BK}}{\ensuremath{\mathbb {K}}\xspace}

\newcommand{\BS}{\ensuremath{\mathbb {S}}\xspace}

\newcommand{\BZ}{\ensuremath{\mathbb {Z}}\xspace}

\newcommand{\CA}{\ensuremath{\mathcal {A}}\xspace}

\newcommand{\CF}{\ensuremath{\mathcal {F}}\xspace}

\newcommand{\CH}{\ensuremath{\mathcal {H}}\xspace}

\newcommand{\CK}{\ensuremath{\mathcal {K}}\xspace}

\newcommand{\CM}{\ensuremath{\mathcal {M}}\xspace}
\newcommand{\CN}{\ensuremath{\mathcal {N}}\xspace}

\newcommand{\CP}{\ensuremath{\mathcal {P}}\xspace}

\newcommand{\CT}{\ensuremath{\mathcal {T}}\xspace}

\newcommand{\CW}{\ensuremath{\mathcal {W}}\xspace}
\newcommand{\CX}{\ensuremath{\mathcal {X}}\xspace}

\newcommand{\tF}{{\widetilde{F}}}

\newcommand{\ta}{{\widetilde{a}}}
\newcommand{\tb}{{\widetilde{b}}}
\newcommand{\tc}{{\widetilde{c}}}

\newcommand{\Ad}{{\mathrm{Ad}}}
\newcommand{\ad}{{\mathrm{ad}}}

\DeclareMathOperator{\Aut}{Aut}

\DeclareMathOperator{\Gal}{Gal}

\DeclareMathOperator{\Ker}{Ker}

\DeclareMathOperator{\Nm}{Nm}

\DeclareMathOperator{\Res}{Res}

\newcommand{\Sc}{{\mathrm{sc}}}

\DeclareMathOperator{\vol}{vol}

\newtheorem{theorem}{Theorem}
\newtheorem{proposition}[theorem]{Proposition}
\newtheorem{lemma}[theorem]{Lemma}

\newtheorem{corollary}[theorem]{Corollary}

\theoremstyle{definition}

\newtheorem{remark}[theorem]{Remark}

\def\af{\text{af}}

\def\der{\text{der}}
\def\pr{\text{pr}}
\def\Tr{\text{Tr}}
\def\Del{\text{Del}}
\def\Kaz{\text{Kaz}}

\newcommand{\bcF}{{\breve{\CF}}}
\newcommand{\Fu}{{\breve F}}

\numberwithin{equation}{section}
\numberwithin{theorem}{section}

\setitemize[0]{leftmargin=*,itemsep=\the\smallskipamount}
\setenumerate[0]{leftmargin=*,itemsep=\the\smallskipamount}

 \newcommand{\bF}{{\breve{F}}}
  
\newcommand{\bW}{{\breve{W}}}
\newcommand{\bR}{{\breve{R}}}

\newcommand{\bl}{{\breve{l}}}
\newcommand{\bb}{{\breve{b}}}
\newcommand{\bI}{{\breve{I}}}

\newcommand{\bT}{{\breve{T}}}

\newcommand{\ba}{{\breve{a}}}
\newcommand{\bc}{{\breve{c}}}
\newcommand{\bt}{{\breve{t}}}

\newcommand{\bs}{{\breve{s}}}

\newcommand{\bn}{{\breve{n}}}

\newcommand{\bz}{{\breve{z}}}

\newcommand{\bw}{{\breve{w}}}
\newcommand{\bv}{{\breve{v}}}

\newcommand{\bal}{{\breve{\mathbcal{a}}}}

\newcommand{\bBS}{\breve{\BS}}

\newcommand{\btau}{{\breve{\tau}}}

\newcommand{\bnu}{{\breve{\nu}}}
\newcommand{\be}{{\breve{\eta}}}
\newcommand{\bea}{{\be_{\ad}}}

\newcommand{\blambda}{{\breve{\lambda}}}

\newcommand{\al}{{{\mathbcal{a}}}}

\begin{document}
\title[]{A variant of the Kazhdan isomorphism over close local fields}
\author{Radhika Ganapathy}
\address{Department of Mathematics, Indian Institute of Science, Bengaluru, Karnataka  - 560012, India.}
\email{radhikag@iisc.ac.in}


\bigskip

\begin{abstract} Let $G$ be a connected, reductive group over a non-archimedean local field $F$.  For a field $F'$ sufficiently close to $F$, we show that the Hecke algebra $\CH(G(F), I_n)$, where $I$ is an Iwahori subgroup of $G(F)$ and $I_n$ the $n$-th congruence subgroup of $I$, is isomorphic to its counterpart over $F'$.

\end{abstract}

\maketitle

\section{Introduction}
The goal of this article is to establish an Iwahori variant of the Kazhdan isomorphism for general connected reductive groups (see Theorem \ref{thm:MainTheorem}). Let us briefly recall the Deligne-Kazhdan correspondence.\\
(a)  Given a local field $F'$ of characteristic $p$ and an integer $n \geq 1$, there exists a local field $F$ of characteristic 0 such that $F'$ is $n$-close to $F$, i.e., $\fkO_F/\fkp_F^n \cong \fkO_{F'}/\fkp_{F'}^n$.    \\
(b) In \cite{Del84},  Deligne proved that if  the fields $F$ and $F'$ are $n$-close, then there is a canonical (there is a choice of uniformizer here, but we will ignore this in the introduction) isomorphism
\[ \Gal(F_s/F)/I_F^n \cong \Gal(F_s'/F')/I_{F'}^n, \] where $I_F$ is the inertia subgroup and $I_F^n$ denotes the $n$-th higher ramification subgroup of $I_F$ with upper numbering. 
This gives a bijection
\begin{align*}
& \text{\{Cont., complex, f.d. representations of $\Gal(F_s/F)$ trivial on $I_F^n$\}}\\
& \longleftrightarrow  \text{\{Cont., complex, f.d. representations of $\Gal(F_s'/F')$ trivial on $I_{F'}^n$\}}. 
\end{align*}
Moreover, all of the above holds when $\Gal(F_s/F)$ is replaced by $W_F$, the Weil group of $F$.\\
(c)  Let $G$ be a split, connected reductive group defined over $\BZ$. For an object $X$ associated to the field $F$, we will use the notation $X'$ to denote the corresponding object over $F'$.  In \cite{kaz86}, Kazhdan proved that  given $n \geq 1$, there exists $l \geq n$ such that if $F$ and $F'$ are $l$-close,  there is a natural isomorphism of Hecke algebras $\Kaz_n:\CH(G(F), K_n) \rightarrow \CH(G(F'), K_n')$, where $K_n $ is the $n$-th usual congruence subgroup of $G(\fkO_F)$. 
Hence, when the fields $F$ and $F'$ are sufficiently close, we have a bijection
 \begin{align*}
 &\text{\{Irreducible  admissible $\BC$-representations $(\pi, V)$ of $G(F)$ such that $\pi^{K_n} \neq 0$\}} \\
  &\longleftrightarrow\text{\{Irreducible admissible $\BC$-representations  $(\pi', V')$ of $G(F')$ such that $\pi'^{K_n'} \neq 0$\}}. 
\end{align*}
These results suggest that, if one understands the representation theory of $\Gal(F_s/F)$ for all  local fields $F$ of characteristic 0, then one can use it to understand the representation theory of $\Gal(F_s'/F')$ for a local field $F'$ of characteristic $p$, and similarly, with an understanding of the representation theory of ${G}(F)$ for all local fields $F$ of characteristic 0, one can study the representation theory of ${G}(F')$, for $F'$ of
characteristic $p$. This philosophy has proved helpful in studying the local Langlands correspondence for split reductive groups in characteristic $p$ with an understanding of the local Langlands correspondence of such groups in characteristic 0 (see \cite{Bad02, Lem01,  Gan15, ABPS14, GV17}). However, in many cases, a variant of the Kazhdan isomorphism has proved useful in studying questions related to the local Langlands correspondence. Let us loosely recall what this variant is and some consequences of it.
Let $G$ be split over $\BZ$ and $I$ be an Iwahori subgroup of $G(F)$ and let $I_n$ be the $n$-th congruence subgroup of $I$. The following results were proved in \cite{Gan15}.
\begin{enumerate}
\item When the fields $F$ and $F'$ are sufficiently close, we have a natural algebra isomorphism $\zeta_n: \CH(G(F), I_n) \xrightarrow{\cong} \CH(G(F'), I_n')$. This yields a  bijection
 \begin{align*}
 &\text{\{Irreducible  admissible $\BC$-representations $(\pi, V)$ of $G(F)$ such that $\pi^{I_n} \neq 0$\}} \\
  &\longleftrightarrow\text{\{Irreducible admissible $\BC$-representations  $(\pi', V')$ of $G(F')$ such that $\pi'^{I_n'} \neq 0$\}}. 
 \end{align*}
 \item If $\pi \leftrightarrow_n\pi'$ as above, then $\pi$ is generic if and only if $\pi'$ is. It was further shown that that the local coefficients in the Langlands-Shahidi method, used to inductively define the  $L$ and $\gamma$-factors, are preserved over close local fields.
 
\end{enumerate}
These results played a crucial role in establishing the local Langlands correspondence for $\mathrm{GSp}_4$ and of \textit{split} classical groups in \cite{Gan15, GV17}). 

In this article, we prove (1) for general connected, reductive $G$. Using this, we deduce a slightly stronger version of \cite[Theorem 4.1]{Gan22}. (2) will be established for quasi-split groups in a forthcoming work \cite{AnanPreprint}. 
\subsection*{The results}  Let us explain the idea of the proof of (1). Let $G$ be a connected, reductive group over $F$, $A$ a maximal $F$-split torus in $G$, $S$  a maximal $\bF$-split $F$-torus containing $A$, $T = Z_G(S)$.  The Iwahori-Weyl group $W = N_G(S)(F)/T(F)_1$ is a quasi-Coxeter group, that is $W = W_\af \rtimes \Omega$ where $(W_\af, \BS)$ is a Coxeter group and $\Omega$ is a certain finitely generated abelian group. Exploiting this structure, we write down a presentation for the Hecke algebra $\CH(G(F), I_n), n \geq 1$. See Theorem \ref{thm:howe-tits} for the complete statement.
\begin{theorem}\label{Thm1}
For $w \in W$, let $m(w) \in N_G(S)(F)$ be a representative of $w$. The Hecke algebra $\CH(G(F), I_n)$ has generators
\begin{enumerate}
\item $\mathbbm{1}_{I_n m(s) I_n}, s \in \BS$,
\item $\mathbbm{1}_{I_n m(\tau) I_n},\; \tau \in \Omega$,
\item $\mathbbm{1}_{I_n g I_n}, g \in I$,
\end{enumerate}
subject to an exhaustive list of relations.
\end{theorem} Note that to write down this presentation, we have made a choice of representatives $m(w) \in N_G(S)(F)$ of $w \in W$. Now, let $n \geq 1$ and assume that $G$ splits over an at most $n$-ramified extension of $F$. Let $F'$ be at least $n$-close to $F$. Let $(G', T', S', A')$ be the corresponding data over $F'$. In order to establish (1), we need to choose a ``compatible" set of representatives $m(w)' \in N_G(S)(F')$ for $w \in W$. To do this, we first establish a Kazhdan isomorphism for normalizers of split tori; more precisely we prove the following theorem. 
\begin{theorem}(see Theorem \ref{thm:KazNormalizers})\label{Thm2} Let $n \geq 1$ as above and let $T_n$ be the $n$-th minimal congruent filtration of $T(F)$. For $n\geq 1$, there exists $ e>>n$ such that if $F'$ is $e$-close to $F$, there exists an group isomorphism \[\CN_n: N_G(S)(F)/T_n \xrightarrow{\cong} N_{G'}(S')(F')/T_n'\] such that following diagram is commutative. 
\[
\begin{tikzcd}
   1\arrow [r]& T(F)_1/T_n \arrow[d, "\CT_n"] \arrow[r, "i"] & N_G(S)(F)/T_n \arrow[d, "\CN_n"] \arrow[r, "p"] & W \arrow[d, "\CW_n"] \arrow[r, " "] & 0 \\
   1\arrow [r]& T'(F')_1/T_n' \arrow[r, "i"] & N_{G'}(S')(F')/T'_n \arrow[r, "p'"] & W' \arrow [r] & 0
\end{tikzcd}
\]
Here $\CT_n$ is the isomorphism of Chai-Yu (see Theorem \ref{CY}) and $\CW_n$ is the isomorphism of Iwahori-Weyl groups induced by the Deligne isomorphism (see Lemma \ref{lem:WW'}).
\end{theorem}
The proof of this result involves constructing compatible set-theoretic sections of $W$ (resp. $W'$) in $N_G(S)(F)$ (resp. $N_{G'}(S')(F')$) and relies on the ideas in \cite{GH23, Gan24}.   Write $m(w) \leftrightarrow_n m(w)'$ if the image of $m(w) \mod T_n$ under $\CN_n$ is $m(w)' \mod T_n'$.  Using these results, we establish the following theorem.

 \begin{theorem} (see Theorem \ref{thm:MainTheorem})
     Let $G$ be a connected, reductive group over $F$, $A$ a maximal $F$-split torus in $G$, $S$  a maximal $\bF$-split $F$-torus containing $A$, $T = Z_G(S)$. Let $n \geq 1$, let $e\geq n$ be as in Theorem \ref{Thm2}, and let $F'$ be at least $e$-close to $F$ and let $(G', A', S', T')$ be the corresponding objects over $F'$. Let $\al$ be an alcove in $ \CA(A,F)$ and $\al' = \CA_n(\al)$. Let $I$ be the Iwahori subgroup attached to $\al$ and let $I_n$ be the $n$-th congruence subgroup of $I$. For each $w \in W$, let $m(w) \in N_G(S)(F)$ and $m(w)' \in N_{G'}(S')(F')$ be such that $m(w) \leftrightarrow_n m(w)'$. There is a unique isomorphism of Hecke algebras $\zeta_n: \CH(G(F), I_n) \rightarrow \CH(G'(F'), I_n')$ such that
     \begin{enumerate}
         \item $\mathbbm{1}_{I_n m(s) I_n} \mapsto \mathbbm{1}_{I_n' m(s)' I_n'}, s \in \BS$,
\item $\mathbbm{1}_{I_n m(\tau) I_n} \mapsto \mathbbm{1}_{I_n' m(\tau)' I_n'},\; \tau \in \Omega_\al$,
\item $\mathbbm{1}_{I_n g I_n} \mapsto \mathbbm{1}_{I_n' g' I_n'}, g \in I, g' \in I', g\leftrightarrow_n g'$.
     \end{enumerate}
 \end{theorem}
Note that Theorem \ref{Thm2} gives us a vector space isomorphism that matches the generators in (1) - (3) above with their counterparts over $F'$. The main part of the proof of this theorem involves checking that the exhaustive list of relations of Theorem \ref{Thm1} also match with their counterparts over $F'$; particular care is needed for relations that arise from Tits' axiom (T3) and this is carried out in Section \ref{sec:T3}. 

 Finally, we use these results to obtain a stronger version of the main theorem of \cite{Gan22}. Let $M  =Z_G(A)$ and $M_n$ be the $m$-th congruence subgroup of $M(F)$.  We use the isomorphism $\CN_n$ of Theorem \ref{Thm2} to construct an isomorphism $\CN_n^\dagger: N_G(A)(F)/M_n \rightarrow N_{G'}(A')(F')/M_n'$ when the fields $F$ and $F'$ are $e$-close (see Corollary \ref{cor:KazhdanCor}). This isomorphism restricts to give an isomorphism $\CN_n^{\dagger\dagger}:M(F)/M_n \rightarrow M'(F')/M_n'$ (see Corollary \ref{cor:Nmdag}). Let $K$ be a special maximal parahoric subgroup corresponding to a point $\x_0$ contained in the closure of the alcove $\al$ that determines $I$.   Recall that the main theorem of \cite{Gan18} (see Theorem \ref{PGCLFI}) gives us an isomorphism $p_n:K/K_n \rightarrow K'/K_n'$. Using the Cartan decomposition \cite{HR10}, we construct a $\BC$-vector space isomorphism 
 \begin{align*}
    \Kaz_n: \CH(G(F), K_n) &\rightarrow \CH(G'(F'), K_n'), \\\vol(K_n, dg)^{-1}  \mathbbm{1}_{K_n k_1 m(\lambda)k_2 K_n} &\mapsto \vol(K_n', dg')^{-1} \mathbbm{1}_{K_n' k_1' m(\lambda)'k_2' K_n'},
\end{align*} where $p_n(k_i \mod K_n) = k_i' \mod K_n', 1=1,2$. 
It is easy to see that  $I_n \subset K_n$ and that the map $\zeta_n$ restricted to $\CH(G(F), K_n)$ is $\Kaz_n$, so $\Kaz_n: \CH(G(F), K_n) \rightarrow \CH(G'(F'), K_n')$ becomes an algebra isomorphism when the fields are just $e$-close (see Theorem \ref{thm:MainTheoremK} and compare with \cite[Theorem 4.1]{Gan22}).  
\section*{Acknowledgements} I thank Sandeep Varma for his detailed comments and suggestions on a previous draft of this article.
\section{Preliminaries and recollections}
\subsection{Deligne's theory} Let $F$ be a non-archimedean local field, $\fkO_F$ its ring of integers, $\fkp_F$ its maximal ideal, and $\varpi_F$ a uniformizer. Fix a separable closure $F_s$ of $F$ and let $\Gamma_F= \Gal(F_s/F)$. Let $\bF$ be the completion of the maximal unramified extension of $F$ contained in $F_s$ and let $\sigma \in \Aut(\bF/F)$ denote the Frobenius automorphism. 

Let $n \geq 1$.  Let $I_F$ be the inertia group of $F$ and  $I_F^n$ be its $n$-th  higher ramification subgroup with upper numbering (cf. \cite[Chapter IV]{Ser79}). Let us summarize the results of Deligne \cite{Del84} that will be used later in this work.  Deligne considered the triplet $\Tr_n(F) = (\fkO_F/\fkp_F^n, \fkp_F/\fkp_F^{n+1}, \epsilon)$, where $\epsilon$ = natural\pagebreak[2] projection of $\fkp_F/\fkp_F^{n+1}$ on $\fkp_F/\fkp_F^n$, and proved that $ \Gamma_F/I_F^n$, 
together with its upper numbering filtration, is canonically determined by $\Tr_n(F)$. Hence an isomorphism of triplets $\psi_n: \Tr_n(F) \rightarrow \Tr_n(F')$ gives rise to an isomorphism
\begin{equation}\label{Deliso}
\Gamma_F/I_F^n \xrightarrow{\Del_n} \Gamma_{F'}/I_{F'}^n
\end{equation}
that is unique up to inner automorphisms (see\cite[Equation 3.5.1]{Del84}). More precisely, given an integer $f \geq 0$, let $ext(F)^f$ be the category of finite separable extensions $E/F$  satisfying the following condition: The normal closure $E_1$ of $E$ in $F_s$ satisfies $\Gal(E_1/F)^f = 1$. Deligne proved that an isomorphism $\psi_n: \Tr_n(F) \rightarrow \Tr_n(F')$ induces an equivalence of categories
$ext(F)^n \rightarrow ext(F')^n$. Here is a partial description of the map $\Del_n$ (see \cite[Section 1.3]{Del84}).  Let $L$ be a finite totally ramified Galois extension of $F$ satisfying $I(L/F)^n = 1$ (here $I(L/F)$ is the inertia group of $L/F$). Then  $L = F(\alpha)$ where $\alpha$ is a root of an Eisenstein polynomial \[P(x) = x^k + \varpi_F\sum a_ix^i\] for $a_i \in \fkO_F$.  Let $a_i' \in \fkO_{F'}$ be such that $a_i \mod \fkp_F^n \rightarrow a_i' \mod \fkp_{F'}^n$. So $a_i'$ is well-defined mod $\fkp_{F'}^n$.
Then the corresponding extension $L'/F'$ can be obtained as $L' = F'(\alpha')$ where $\alpha'$ is a root of the polynomial \[P'(x) = x^k + \varpi_{F'} \sum a_i'x^i\] where $\varpi_F \mod \fkp_F^n \rightarrow \varpi_{F'} \mod \fkp_{F'}^n$ under $\psi_n$.  The assumption that $I(L/F)^n =1$ ensures that the extension $L'$ does not depend on the choice of $a_i'$, up to a unique isomorphism.
\subsection{Kazhdan's theory}\label{KazhdanIsomorphism}
Let us recall the results of \cite{kaz86}. Let $G$ be a split connected reductive group defined over $\BZ$. Let $K_n = \Ker({G}(\fkO_F) \rightarrow {G}(\fkO_F/\fkp_F^{n}))$ be the $n$-th usual congruence subgroup of $G$.
Fix a Haar measure $dg$ on $G$ with $\vol(K_n; dg) =1$.  The set $\{ \mathbbm{1}_{K_n x K_n}| x \in G(F)\}$ forms a $\mathbb{C}$-basis of the Hecke algebra $\CH(G(F), K_n)$ (of compactly supported $K_n$-bi invariant complex valued functions on $G(F)$).
Let \[X_*({T})_+=\{\lambda \in X_*({T}) \,| \,\langle \alpha, \lambda\rangle \,\geq 0 \; \forall\;\alpha \in \Phi^+\}.\] Let $\varpi_\lambda = \lambda(\varpi_F)$ for $\lambda \in X_*({T})_+$. Consider the Cartan decomposition of $G$:
\[ G(F) = \displaystyle{\coprod_{\lambda \in X_*({T})_+} {G}(\fkO_F)\varpi_\lambda {G}(\fkO_F)}.\]

The set $ {G }(\fkO_F)\varpi_\lambda{G}(\fkO_F)$ is a homogeneous space of the group $ {G }(\fkO_F)\times {G}(\fkO_F)$ under the action $(a,b).g = agb^{-1}$. 
The set $\{ {K_n}xK_n| x \in {G }(\fkO_F)\varpi_\lambda {G}(\fkO_F) \}$ is then a homogeneous space of the finite group ${G}(\fkO_F/\fkp_F^n) \times {G}(\fkO_F/\fkp_F^n)$. 
 Let $\Gamma_\lambda \subset  {G}(\fkO_F/\fkp_F^n) \times {G}(\fkO_F/\fkp_F^n)$ be the stabilizer of the double coset $K_n \varpi_\lambda K_n$.
 Kazhdan  observed that the obvious isomorphism 
  \begin{align}\label{Kmiso}
  G(\fkO_F)/K_n \cong {G}(\fkO_F/\fkp_F^n)  \xrightarrow{\cong}  {G}(\fkO_{F'}/\fkp_{F'}^n)  \cong G(\fkO_{F'})/K_n'
  \end{align}
    maps $\Gamma_\lambda \rightarrow \Gamma_\lambda'$, where $\Gamma_\lambda'$ is the corresponding object for $F'$.
  Let $T_\lambda \subset {G }(\fkO_F)\times {G}(\fkO_F) $ be a set of representatives of $\left({G}(\fkO_F/\fkp_F^n)\times {G}(\fkO_F/\fkp_F^n)\right) /\Gamma_\lambda$. 
Similarly define $T_{\lambda}'$. Then we have a bijection $T_\lambda \rightarrow T_\lambda'$. Kazhdan constructed 
an isomorphism of $\mathbb{C}$-vector spaces
\begin{align*} \CH(G(F), K_n) \xrightarrow{\Kaz_n} \CH(G(F'), K_n')
\end{align*}
by requiring that
\begin{align*}
\mathbbm{1}_{K_n a_i\varpi_\lambda a_j^{-1} K_n} \mapsto \mathbbm{1}_{K_n a_i'\varpi'_\lambda a_j'^{-1} K_n}
 \end{align*}
for all $\lambda \in X_*({T})_+$ and $(a_i,a_j) \in T_\lambda$, where
$(a_i',a_j')$ is the image of $(a_i, a_j)$ under the
bijection $T_{\lambda} \rightarrow T_\lambda'$ (recall that $\varpi_F \mod \fkp_F^n \mapsto \varpi_{F'} \mod \fkp_{F'}^n$ via $\psi_n$). He then proved the following theorem.
\begin{theorem}[Theorem A of \cite{kaz86}] \label{Kaziso} Given $n \geq 1$, there exists $ l \geq n$ such that if $F$ and $F'$ are $l$-close with $\psi_l:\Tr_l(F) \xrightarrow{\cong} \Tr_l(F')$, the map $\Kaz_n$ constructed above is an algebra isomorphism.
\end{theorem}
An irreducible, admissible representation $(\tau, V)$ of $G(F)$ such that $\tau^{K_n} \neq 0$ naturally becomes an $\CH(G(F), K_n)$-module. Hence, if the fields $F$ and $F'$ are sufficiently close,  $\Kaz_n$ gives a  bijection
 \begin{align}\label{Kazreptrans}
 &\text{\{Iso. classes of irr. ad. representations $(\tau, V)$ of $G(F)$ with $\tau^{K_n} \neq 0$\}}\nonumber \\
  & \longleftrightarrow\text{\{Iso. classes of irr. ad. representations  $(\tau', V')$ of $G'(F')$ with $\tau'^{K_n'} \neq 0$\}}.
\end{align}

Theorem \ref{Kaziso} has been generalized to general connected, reductive groups in \cite{Gan18, Gan22}. The main goal of \cite{Gan18} is to study the reduction of parahoric group schemes, attached to points or facets in the Bruhat-Tits building of a connected reductive group $G$ over $F$, mod $\fkp_F^n$ and prove they are isomorphic for sufficiently close fields.  We will first recall the result of Chai-Yu \cite{CY01} for tori and then summarize the results of \cite{Gan18} that will be used in this work. In the process we will also introduce some notation that will be needed for the rest of the article.
\subsection{The case of tori by Chai-Yu}\label{CY} Let $T$ be a torus over $F$. Then $T$ is determined by the $\Gamma_F$-module $X_*(T)$. Let $\CT^{ft}$ be the Neron-Raynaud model of $T$ and $\CT$ its identity component. Let $n \geq 1$ be such that $T$ splits over an  at most $n$-ramified Galois extension of $F$.  Then the action of $\Gamma_F$ on $X_*(T)$ factors through $\Gamma_F/I_F^n$. For any field $F'$ that is at least $n$-close to $F$, we obtain a torus $T'$ over $F'$  via the action of $\Gamma_{F'} \rightarrow \Gamma_{F'}/I_{F'}^n \xrightarrow[\cong]{\Del_n^{-1}}\Gamma_F/I_F^n$ on $X_*(T)$. This torus splits over an at most $n$-ramified extension of $F'$. Let $\CT'$ be the identity component of the N\'eron-Raynaud model of $T'$. 
 \begin{theorem}[Section 9 of \cite{CY01}]\label{MTCY} Let $n \geq 1$ and let $h$ be as in \cite[Section 8]{CY01}. Assume $e\geq n+3h$. Then an isomorphism of truncated data $\psi_e:\Tr_e(F) \rightarrow \Tr_e(F')$ induces a canonical isomorphism of group schemes $\CT_n: \CT^{ft} \times_{\fkO_F} \fkO_F/\fkp_F^n \rightarrow \CT'^{ft} \times_{\fkO_{F'}} \fkO_{F'}/\fkp_{F'}^n$. In particular, 
\[\CT^{ft} (\fkO_F/\fkp_F^n) \cong \CT'^{ft} (\fkO_{F'}/\fkp_{F'}^n)\] as groups. This isomorphism continues to hold when we replace $\CT^{ft}$ by $\CT$.
\end{theorem}

Next, we summarize the results of \cite{Gan18} that will be used later in the work. 

\subsection{Congruences of parahoric group schemes; quasi-split case}\label{sec:Quasisplitdata} Let $(R,\Delta_0)$ be a based root datum and let $(G_0, T_0, B_0, \{x_\alpha\}_{\alpha \in \Delta_0})$ be a pinned, split, connected, reductive $\BZ$-group with based root datum $(R, \Delta_0)$. We know that the $F$-isomorphism classes of quasi-split groups $G$ that are $F$-forms of $G_0$ are parametrized	by the pointed cohomology set $H^1(\Gamma_F, \Aut(R, \Delta_0))$. Let $E_{qs}(F, G_0)_n$  be the set of $F$-isomorphism classes of quasi-split groups $G^\dagger$ that split (and become isomorphic to $G_0$) over an at most $n$-ramified extension of $F$. It is easy to see that this is parametrized by the cohomology set
$H^1(\Gamma_F/I_F^n, \Aut(R, \Delta_0))$ (See \cite[Lemma 3.1]{Gan18}). 

Let $G^\dagger$ be a quasi-split connected, reductive group over $F$ with $[G^\dagger] \in E_{qs}(F, G_0)_n$ for a suitable $n \geq 1$. Let $L$ be the atmost $n$-ramified Galois extension of $F$ that splits $G^\dagger$ and let $\tF = L\bF$. Let $(\tilde R, \tilde\Delta_0)$ be the based root datum of $G_{0, \tF}$. We have $G_\tF^\dagger \cong G_{0, \tF}$ and obtain data $(G^\dagger, T^\dagger, B^\dagger)$, where $T^\dagger$ is a maximal $F$-torus and $B^\dagger$ is an Borel subgroup of $G^\dagger$ containing $T^\dagger$ and defined over $F$. Let $S^\dagger$ be the $F$-torus that is maximal $\bF$-split and contained in $T^\dagger$; so $S^\dagger$ is the maximal $\bF$-split component of $T^\dagger$ and corresponds to the $\BZ$-module $X_*(T^\dagger)^{I_F}$. Let $A^\dagger$ be the maximal $F$-split component of $T^\dagger$. Then $A^\dagger$ is maximal $F$-split in $G^\dagger$ and $X_*(A^\dagger) = X_*(T^\dagger)^{\Gamma_F}$. We fix a Chevalley-Steinberg pinning $\{x_\ta\;|\; \ta \in \tilde\Delta_0\}$ of $G_\tF^\dagger$ relative to $T^\dagger$ (see \cite[\S 4.1.3]{BT2}), which extends to a Chevalley-Steinberg system  $x_\ta: \BG_a \xrightarrow{\cong} U_\ta$ for all $\ta \in \tilde\Phi(G^\dagger,T^\dagger)$ and is compatible with the action of $\Gal(\tF/F)$. The valuation attached to this Chevalley-Steinberg system determines an extra special vertex in $\CA(A^\dagger,F)$ which is denoted as $v_0$. Choose an alcove $\al^\dagger \subset \CA(A^\dagger, F)$ whose closure contains $v_0$. There exists a $\sigma^\dagger$-stable alcove $\bal^\dagger \in \CA(S,F)$ such that $\al^\dagger = (\bal^\dagger)^{\sigma^\dagger}$. Let $\breve\Phi_{af}(G^\dagger,S^\dagger)$ be the set of affine roots of $G^\dagger(\bF)$, and $\breve\Delta^\dagger$ the set of affine roots whose vanishing hyperplanes form the walls of $\bal^\dagger$. Let $\breve\Delta_0^\dagger \subset \breve\Delta^\dagger$ be the set of affine roots that vanish at $v_0$. The Chevalley-Steinberg system above then gives a $\sigma^\dagger$-stable set of pinnings $\{x_\ba\;|\; \ba \in \breve\Delta_0^\dagger\}$. 

 Using the Deligne isomorphism, it is shown in \cite[Lemma 3.3]{Gan18} that there is a bijection $E_{qs}(F, G_0)_n \rightarrow E_{qs}(F', G_0')_n,\;\, G^\dagger \rightarrow G'^\dagger,$ provided $F$ and $F'$ are $n$-close.  
Moreover, with the cocycles chosen compatibly, this will yield corresponding data  $(G'^\dagger, T'^\dagger, B'^\dagger)$ over $F'$, together with an isomorphism $X_*(T^\dagger) \rightarrow X_*(T'^\dagger)$ that is $\Del_n$-equivariant (see \cite[Lemma 3.4]{Gan18}). 
Let $\breve\CA_n^\dagger: \CA(S^\dagger,\bF) \rightarrow \CA(S'^\dagger, \bF')$ be the $\sigma^\dagger$-equivariant simplicial isomorphism in \cite[Proposition 4.4 and Lemma 4.9]{Gan18}), that is $\breve\CA_n^\dagger \circ \sigma^\dagger = \sigma'^\dagger\circ \breve\CA_n^\dagger$ with $\sigma'^\dagger$ as in \textit{loc.cit}. 
This then yields a simplicial isomorphism $\CA_n^\dagger: \CA(A^\dagger, F) \rightarrow \CA(A'^\dagger, F')$. Let $\CF^\dagger$ be a facet in $\CA(A^\dagger,F)$ and $\CF'^\dagger = \CA_n^\dagger(\CF^\dagger)$. 
We then have the following theorem:

\begin{theorem}[Theorem 4.5 and Proposition 4.10 of \cite{Gan18}]\label{PGCLFQ}
Let $n\geq 1$. Let $e$ be as in Theorem \ref{MTCY}. An isomorphism of truncated data $\psi_e:\Tr_e(F) \rightarrow \Tr_e(F')$ induces an isomorphism of the group schemes $p_n^\dagger: \CP_{\CF^\dagger} \times_{\fkO_F} \fkO_F/\fkp_F^n \xrightarrow{\cong} \CP_{\CF'^\dagger} \times_{\fkO_{F'}} \fkO_{F'}/\fkp_{F'}^n$ that is uniquely characterized by the following properties:
\begin{enumerate}
    \item $p_n^\dagger$ restricts to $\CT_n$ of Theorem \ref{MTCY} on $\CT \times_{\fkO_F} \fkO_F/\fkp_F^n$,
    \item For each $a \in \Phi(G^\dagger, A^\dagger)$, $p_n^\dagger$ restricts to the natural isomorphism of root subgroup schemes $U_{a, \CF^\dagger} \times_{\fkO_F} \fkO_F/\fkp_F^n$ (see \cite[Corollary 4.8]{Gan18}). 
\end{enumerate} In particular, 
\[\CP_{\CF^\dagger} (\fkO_F/\fkp_F^n) \cong \CP_{\CF'^\dagger} (\fkO_{F'}/\fkp_{F'}^n)\] as groups. 
\end{theorem}
\begin{remark}
 The isomorphism $p_n^\dagger$ is constructed in  \cite[Theorem 4.5 and Proposition 4.10]{Gan18} and satisfies (1) and (2) above. To see that $p_n^\dagger$ is uniquely characterized by these properties, note that if $q_n^\dagger$ is another such isomorphism that satisfies (1) and (2) above, then $ q_n^\dagger$ agrees with $p_n^\dagger$ on $\CX_{\CF^\dagger} \times_{\fkO_F} \fkO_F/\fkp_F^n$ where $\CX_{\CF}$ is as in \cite[Section 2.D.3]{Gan18}, and the required claim follows from the Artin-Weil theorem on uniqueness of solutions to birational group laws (see \cite[Proposition 3, Section 5.1]{BLR}).  
\end{remark}
Let $\bal'^\dagger = \breve\CA_n^\dagger(\bal^\dagger)$. We fix a compatible Chevalley-Steinberg system of pinnings $\{x_\ta'\;|\; \ta \in \tilde\Delta_0^\dagger\}$ that is $\Del_n$-equivariant as in \cite[Remark 4.A.1]{Gan18}. 
The valuation attached to this system determines a point $v_0'$ in the closure of $ \al'^\dagger = (\bal'^\dagger)^{\sigma'^\dagger} = \CA_n(\al^\dagger)$ and $v_0' = \CA_n^\dagger(v_0)$.
We accordingly have $\breve\Delta_0'^\dagger \subset \breve\Delta'^\dagger$ and a pinning $\{x_{\ba'}'\;|\; \ba' \in \breve\Delta_0'^\dagger\}$. 

\subsection{Congruences of parahoric group schemes: Inner forms} Let $G$ be a connected, reductive group over $F$ and let $G^\dagger$ be its unique quasi-split inner form that is defined over $F$. We assume that $[G^\dagger] \in E_{qs}(F, G_0)_n $.  We recall that any connected reductive group is an inner form of a quasi-split group, and the isomorphism classes of inner twists of a quasi-split group $G^\dagger$ over $F$ is parametrized by the cohomology set $H^1(\Aut(\Fu/F), G_{\ad}^\dagger(\Fu))$.  With data $(G^\dagger,T^\dagger, B^\dagger)$ corresponding to $(G'^\dagger, T'^\dagger, B'^\dagger)$ as above, it is shown in  \cite[Lemma 5.1]{Gan18} that \[H^1(\Aut(\Fu/F), G_{\ad}^\dagger(\Fu)) \cong H^1(\Aut(\Fu'/F'), G_{\ad}'^\dagger(\Fu'))\]
as pointed sets if the fields $F$ and $F'$ are $n$-close using the work of Kottwitz (see \cite{Kot16}). Using the ideas of Debacker-Reeder \cite{DR} it is further possible to refine the above and obtain an isomorphism at the level of cocycles. This allows us to construct ``compatible" Frobenius morphisms $\sigma$ and $\sigma'$ over $F$ and $F'$ respectively and yields data $(G, S, A)$ where $G = (G_\bF^\dagger)^{\sigma}$ is a connected reductive group over $F$ that is an inner form of $G^\dagger$, a maximal $\Fu$-split $F$-torus $S$ that contains a maximal $F$-split torus $A$ of $G$, and similarly $(G',S',A')$ over $F'$, together with a $\sigma$-equivariant simplicial isomorphism $\CA_{n}: \CA(S,\Fu) \rightarrow \CA(S',\Fu')$. Let us explain the construction of $\sigma$ in more detail. We note here that we denote the quasi-split Frobenius over $F$ and $F'$ as $\sigma^\dagger$ and $\sigma'^\dagger$ respectively, so that $G(F) = G(\bF)^{\sigma^\dagger}$ and $G(F') = G(\bF')^{\sigma'^\dagger}$. 

 Let $\bal^\dagger$ be an $\sigma^\dagger$-stable alcove in $\CA(S^\dagger,\bF)$ as above.  By \cite[Corollary 2.4.3]{DR}, we have isomorphisms
\[H^1(\Aut(\Fu/F), \Omega_{\bal^\dagger, \ad}) \cong H^1(\Aut(\Fu/F), G_{\ad}^\dagger(\Fu)).\]

Let $c$ be a cocycle in  $Z^1(\Aut(\Fu/F), \Omega_{\bal^\dagger, \ad})= \Omega_{\bal^\dagger, \ad}$.
Let $G^*$ be the inner form of $G$ determined by $c$. Let $c(\sigma^\dagger)=\bnu_\ad^\dagger$ for some $\bnu_\ad^\dagger \in \Omega_{\bal^\dagger, \ad}$.
Write $\bnu_\ad^\dagger = t_{\bea}^\dagger\bz^\dagger$ where $\bea^\dagger\in X_*(T_{\ad}^\dagger)_{I_F}$, $t_\bea^\dagger$ denotes the translation by $\bea^\dagger$, and $\bz^\dagger \in W(G^\dagger,S^\dagger)$.  
Let $\varpi_\tF$ be a uniformizer of $\tF$ and let $n_{\bea}^\dagger =\Nm_{L/\bF}(\tilde\eta_{\ad}^\dagger(\varpi_\tF)) \in T_\ad^\dagger(\bF)$ be a representative of $t_{\bea}^\dagger$; here $\tilde\eta_\ad^\dagger \in X_*(T_\ad^\dagger)$ with $\pr(\tilde\eta_\ad^\dagger) = \bea^\dagger$. 
For each $\ba^\dagger \in \breve\Delta(G^\dagger,S^\dagger)$, let $n_{s_\ba}^\dagger = x_\ba^\dagger(1) x_{-\ba}^\dagger(1) x_\ba^\dagger(1) \in N_G(S)(\bF)$ where  $\{x_\ba^\dagger\;|\; \ba^\dagger \in \breve\Phi(G^\dagger,S^\dagger)\}$ is the $\sigma^\dagger$-stable system of pinnings fixed above. 
For $\bz^\dagger = W(G^\dagger,S^\dagger)$, write $\bz^\dagger = s_{\ba_1}^\dagger \cdots s_{\ba_k}^\dagger$ where $\ba_i ^\dagger\in \breve\Delta(G^\dagger,S^\dagger)$. Set $n_\bz^\dagger = n_{s_{\ba_1}}^\dagger\cdots n_{s_{\ba_k}}^\dagger$. 
Then $n_\bz^\dagger \in N_{G^\dagger}(S^\dagger)(\bF)$ and is independent of the choice of reduced expression of $\bz^\dagger$. 
Let $\tc_0(\sigma^\dagger)=n_{\bea}^\dagger n_{\bz}^\dagger$. We now explain/clarify a few points regarding $\tilde c_0$ that were missed out in \cite[Section 5.A]{Gan18}.
Note that the definition of $\tilde c_0$ depends on a few choices, including the lift $\tilde\eta_\ad^\dagger \in X_*(T_\ad^\dagger)$ and the uniformizer $\varpi_\tF$. 
It can be shown using a case-by-case analysis that for a suitable choice of uniformizer $\varpi_\tF$,  $\tc_0 \in Z^1(\sigma^\dagger, N_{\bal^\dagger, \ad})$ that is $\Nm_d(\sigma^\dagger)(n_\bea^\dagger n_\bz^\dagger)=1$ for a suitable $d \geq 1$, where $\Nm_d(\sigma^\dagger)$ is as in \cite[Section 2.1]{DR} and where $N_{\bal^\dagger, \ad} = N_{G_\ad^\dagger}(S_\ad^\dagger)(\breve F) \cap N_{G_\ad^\dagger}(P_{\bal^\dagger, \ad})$ with $P_{\bal^\dagger, \ad}$ the parahoric subgroup attached to $\bal^\dagger$. 
To do this, we first reduce ourselves to the case when $G_{\bF, \ad}^\dagger$ is absolutely simple; then the possible affine Dynkin diagrams of $G_{\bF, \ad}$ are of type $A_n, B_n, C_n, D_n, E_6, E_7, B-C_n$ and $C-B_n$. 
Except for $B-C_n$, the element $n_\bea^\dagger n_\bz^\dagger$ is itself of finite order for a suitable $\varpi_\tF$ and \cite[Lemma 2.1.2]{DR} applies. 
For $B-C_n$, there exists a uniformizer $\varpi_\tF$ such that $\Nm_2(n_\bea^\dagger n_\bz^\dagger)=1$ and this follows from the fact that $H^2(\Ad(\bz^\dagger) \circ \sigma^\dagger, T_\ad^\dagger(\bF)_1)=1$. 
However, a cleaner construction/argument avoiding such a case-by-case analysis is already present in Debacker-Reeder (\cite[Lemma 2.3.3 and Lemma 2.3.4]{DR}); to elaborate, first note that $\bnu_\ad^\dagger \in Z^1(\sigma^\dagger, \Omega_{\bal^\dagger, \ad})$, so $\Nm_d(\sigma^\dagger)(\bnu_\ad^\dagger)=1$ for a suitable $d \geq 1$ (See \cite[Section 2.1]{DR}). The element $\tilde c_0$ yields a (continuous) cochain in $C^1(\sigma^\dagger, N_{\bal^\dagger, \ad})$. This leads to a 2-cocycle $\tilde a \in Z^2(\Ad(\bz^\dagger) \circ \sigma^\dagger, T_\ad^\dagger(\bF)_1)$ where $\tilde a(s,t) = \tilde c_0(s) ^s\tilde c_0(t) \tilde c_0(st)^{-1}$ (see  the proof of \cite[Proposition 41]{Ser97}).
Using the fact that $H^2(Ad(\bz^\dagger) \circ \sigma^\dagger, T_{\ad}(\bF)_1) = 1$, Debacker-Reeder show that the map $H^1(\sigma, N_{\bal, \ad}) \rightarrow H^1(\sigma, \Omega_{\bal, \ad})$ is surjective (see \cite[Corollary to Proposition 41]{Ser97}), and from this, it follows that there is $t_0 \in T_{\ad}(\bF)_1$ such that $\Nm_d(\sigma)(t_0 n_\bea n_\bz) = 1$. Define $\tc(\sigma) = t_0 n_\bea n_\bz$. This is now a cocycle in $Z^1(\Gal(\bF/F), N_{\bal, \ad}).$ 
Define the Frobenius action $\sigma$ on  element $g\in G^\dagger(\bF)$ by \[\sigma \cdot g = (\tc(\sigma^\dagger)(\sigma^\dagger \cdot g))\] (Here $\sigma^\dagger \cdot g$ denotes the action of $\sigma^\dagger$ on $g \in G^\dagger(\Fu)$). Set $G = (G_\bF^\dagger)^{\sigma}$. Then $G$ is an $F$-inner twist of $G^\dagger$ whose $F$-isomorphism class in determined by the class of $\bnu_\ad^\dagger$ in $H^1(\Aut(\Fu/F), \Omega_{\bal^\dagger, \ad})$. The maximal $\Fu$-split torus $S^\dagger$ of $G^\dagger$ gives a maximal $\Fu$-split, $\Fu$-torus $S$ in $G$. As noted in \cite[Lemma 5.4]{Gan18}, $S$ is defined over $F$ and with $A$ denoting the $F$-split torus of $G$ determined by $X^*(S)^{\sigma}$, $A$ is a maximal $F$-split torus in $G$. 

Now, assume $F'$ is $n$-close to $F$ and let $(G^\dagger, T^\dagger, B^\dagger)$ correspond to $(G'^\dagger, T'^\dagger, B'^\dagger)$ as in Section \ref{sec:Quasisplitdata}. Let $\bal'^\dagger = \CA_n(\bal^\dagger)$. Then $\bal'$ is $\sigma'^\dagger$-stable and $\Omega_{\bal^\dagger, \ad} \cong \Omega_{\bal'^\dagger, \ad}$. Let $\bnu_\ad'^\dagger$ be the image of $\bnu_\ad^\dagger$ under this isomorphism. We analogously construct $\sigma'$ as follows. 
Let $\tc_0(\sigma'^\dagger) = n_{\bea}'^\dagger n_\bz'^\dagger$ where $n_\bea'^\dagger = \Nm_{\tF/\bF} \tilde\eta_\ad^\dagger(\varpi_{\tF'})$, where $\varpi_{\tF'} \mod \fkp_{\tF'}^{nm} \mapsto \varpi_{\tF} \mod \fkp_\tF^{nm}$, and $n_\bz^\dagger$ is chosen using the ``corresponding" Chevalley-Steinberg system fixed in Section \ref{sec:Quasisplitdata} (also see \cite[Section 4.A.1]{Gan22}).

Recall that $\tc(\sigma^\dagger) = t_0n_\bea^\dagger n_\bz^\dagger$ and that $\tilde a(s,t) \in T_{\ad}^\dagger(\bF)_1$ for all $s, t$. 
It is easy to see that under the isomorphism of Theorem \ref{MTCY} for the torus $T_{\ad}^\dagger$ over $\bF$ that $\tilde a(s,t)  \mod T_{ad}^\dagger(\bF)_n \mapsto\tilde a'(s,t) \mod T_{\ad}'^\dagger(\bF')_n$, where $\tilde a'$ is the 2-cocycle in $Z^2(\Ad(\bz^\dagger) \circ \sigma'^\dagger, T_\ad'^\dagger(\bF')_1)$ constructed from $\tilde c_0'$.
Now, from the proof of \cite[Chapter XII, \S3, Lemma 3]{Ser79} of the fact that $ H^2(Ad(\bz^\dagger) \circ \sigma^\dagger, T_{\ad}^\dagger(\bF)_1) = 1$, it follows that we may construct $t_0' \in T_{ad}^\dagger(\bF')_1$ such that $Nm_d(\sigma'^\dagger)(t_0'n_\bea'^\dagger n_\bz'^\dagger)=1$ and such that $t_0  \mod T_{ad}^\dagger(\bF)_n \mapsto t_0' \mod T_{\ad}'^\dagger(\bF')_n$. 
Define $\tc'(\sigma') = t_0'n_\bea'n_\bz'$. Then $\tc' $ lies in $Z^1(\Gal(\bF'/F'), N_{\bal'^\dagger, \ad}')$.
Define the Frobenius action $\sigma'$ on  element $g'\in G'(\bF')$ by \[\sigma' \cdot g' = (\tc'(\sigma'^\dagger)(\sigma'^\dagger \cdot g')),\] 
and set $G'= (G_{\bF'}'^\dagger)^{\sigma'}$ (See \cite[Section 5.A]{Gan18}). 
This yields data $(G', S', A')$ together with a $\sigma$-equivariant simplicial isomorphism $\breve \CA_n: \CA(S, \bF)\rightarrow \CA(S', \bF')$.

\begin{theorem}\label{PGCLFI}[Proposition 6.2 and Corollary 6.3 of \cite{Gan18}]
For $n \geq 1$, let $e>>n$ be as in Theorem \ref{MTCY}. Let $\psi_e:\Tr_e(F) \rightarrow \Tr_e(F')$ be an isomorphism of truncated data. Let $\bcF$ be a $\sigma$-invariant facet in $\CA(S,\Fu)$, $\bcF' = \breve \CA_{n}(\bcF)$, $\CF :=(\bcF)^{\sigma}$ and $\CF' :=(\bcF')^{\sigma'}$. The isomorphism $\breve p_n^\dagger: \CP_{\bcF} \times_{\fkO_\bF} \fkO_\bF/\fkp_\bF^n\rightarrow \CP_{\bcF'} \times_{\fkO_{\bF'}} \fkO_{\bF'}/\fkp_{\bF'}^n$ is $\sigma$-equivariant. 
In particular,
\[\CP_{\CF} (\fkO_F/\fkp_F^n) \cong \CP_{\CF'} (\fkO_{F'}/\fkp_{F'}^n)\] as groups when $F$ and $F'$ are $e$-close.
\end{theorem}
We note that the integer $e$ that appears in this theorem (and Theorem \ref{PGCLFQ}) is the same integer that appears in the work of Chai-Yu in Theorem \ref{MTCY}, applied to a maximal torus of $G^*$. We also note here that the proof written in \cite{Gan18} is for $\tc_0$, but the proof holds verbatim when $\tc_0$ is replaced by $\tc$.

\section{The Kazhdan isomorphism for normalizers of tori}
As in the previous section, let $G$ be a connected, reductive group over $F$ and let $\sigma$ denote the Frobenius morphism on $G(\bF)$ so that $G(F) = G(\bF)^\sigma$. We also have $A, S, T$ where $A$ is a maximal $F$-split torus in $G$, $S$ a maximal $\bF$-split $F$-torus in $G$ containing $A$ and $T = Z_G(S)$ is a maximal $F$-torus in $G$. In this section, we will establish a Kazhdan isomorphism for the group $N_G(S)$. 
\subsection{The Kazhdan isomorphism for tori}  The following theorem is proved in \cite{Gan24A}. 
\begin{theorem}\label{thm:KazTori} Let $T$ be a torus over $F$. Let $\CT^{ft}$ be as in Theorem \ref{MTCY} and $\breve\CT^{ft}$ the model over $\breve F$.
\begin{enumerate}
    \item Let $\omega_{T, \bF}: T(\bF) \rightarrow X_*(T)_{\Gamma_0}/\mathrm{tor}$ denote the valuation homomorphism. It admits a group theoretic section $\nabla_{T, \bF}: X_*(T)_{\Gamma_0}/\mathrm{tor} \rightarrow T(\bF)$ and yields an isomorphism of groups 
    \[T(\bF)/\bT_n \cong X_*(T)_{\Gamma_0}/\mathrm{tor} \times T(\bF)_b/\bT_n\]
    where $T(\bF)_b  = \breve \CT^{ft}(\fkO_\bF)$ and $\bT_n  = \Ker(\breve \CT^{ft}(\fkO_\bF) \rightarrow \breve \CT^{ft}(\fkO_\bF/\fkp_\bF^n))$.
    \item Let $h$ be as in Theorem \ref{MTCY}, let $e \geq n+4h$ and assume $F'$ is $e$-close to $F$ with $\psi_e:\Tr_e(F) \rightarrow \Tr_e(F')$. Then $\psi_e$ induces an isomorphism of groups $\breve\CT_n: T(\bF)/\bT_n \xrightarrow{\cong} T'(\bF')/\bT_n'$ which restricts to the isomorphism of Theorem \ref{MTCY} on $T(\bF)_b/\bT_n$ and to the natural identification $X_*(T)_{\Gamma_0}/\mathrm{tor} \xrightarrow{\cong} X_*(T')_{\Gamma_0'}/\mathrm{tor}$ via $\Del_n$. 
    \item The isomorphism $\breve \CT_n$ is $\sigma$-equivariant and induces an isomorphism of groups $ \CT_n: T(F)/T_n \xrightarrow{\cong} T'(F')/T_n'$. 
    \item Let  $\kappa_{T, \bF}: T(\bF) \rightarrow X_*(T)_{\Gamma_0}$ denote the Kottwitz homomorphism (see \cite[\S 7.2]{Kot97}) and $T(\bF)_1$ its kernel. The isomorphism $\breve \CT_n$ is compatible with the Kottwitz homomorphism $\kappa_{T, \bF}$, that is the following diagram is commutative.

    \[
\begin{tikzcd}
   T(\bF)/\bT_n \arrow[d, "\breve \CT_n"] \arrow[r, "proj"] & T(\bF)/T(\bF)_1 \arrow[d, ""] \arrow[r, "\kappa_{T,\bF}"] & X_*(T)_{\Gamma_0} \arrow[d, "\cong"]  \\
   T'(\bF')/\bT_n' \arrow[r, "proj"] & T'(\bF')/T'(\bF')_1 \arrow[r, "\kappa_{T', \bF'}"] & X_*(T')_{\Gamma_0'}. 
\end{tikzcd}
\]
 An analogous statement holds for $\CT_n$. 
 \end{enumerate}
    
\end{theorem}

\subsubsection{}\label{sec:torusreps} For $\bt \in T(\bF), \bt' \in T'(\bF')$, we will write $\bt \leftrightarrow_n \bt'$ if $\breve\CT_n(\bt \mod \bT_n) = \bt' \mod \bT_n'$. We identify the groups $X_*(T)_{\Gamma_0}$ and $X_*(T')_{\Gamma_0'}$ and fix a set of elements $\{n_\blambda \in T(\bF)\;|\; \blambda\in X_*(T)_{\Gamma_0}\}$ and $\{n_\blambda' \in T'(\bF')\;|\; \blambda\in X_*(T)_{\Gamma_0}\}$ such that
\begin{enumerate}
    \item $\kappa_{T, \bF}(n_\blambda) = \blambda$, $\kappa_{T', \bF'}(n_\blambda') = \blambda$,
    \item $n_\blambda \leftrightarrow_n n_\blambda'$. 
\end{enumerate}
\subsection{Affine Weyl group over $\breve F$} 

Let $\bI$ be the Iwahori subgroup of $G(\bF)$ associated to $\bal$.  Let $\bW = N_G(S)(\bF)/T(\bF)_1$ be the Iwahori-Weyl group of $G(\bF)$. This group fits into an exact sequence
\[1 \rightarrow X_*(T)_{\Gamma_0} \rightarrow \bW \rightarrow \bW_0 \rightarrow 1.\]

Recall that we have chosen an extra special vertex $\bv_0$. With this, we have a semi-direct product decomposition
\begin{align}\label{decomp1}
    \bW\cong X_*(T)_{\Gamma_0} \rtimes \bW_0.
\end{align}

Let $\bBS = \{s_\ba\;|\; \ba \in \breve\Delta\}$ be the set of simple reflections with respect to the walls of $\bal$. Let $\bBS_0 =\{s_\ba\;|\; \ba \in \breve\Delta_0\}$. Let $\bW_{\af} \subset \bW$ be the Coxeter group generated by $\bBS$. Let $T_{\Sc}, N_{\Sc}$ denote the inverse images of $T\cap G_\der$, resp. $N_
G(S)\cap G_\der$ in $G_\Sc$. Let $S_{\Sc}$ denote the $\bF$-split component of $T_{\Sc}$. Then $\bW_{\af}$ may be identified with the Iwahori-Weyl group of $G_{\Sc}$. It fits into the exact sequence
\begin{align}\label{IWGSDP}
    1 \rightarrow \bW_{\af} \rightarrow \bW \rightarrow X^*(Z(\hat G)^{\Gamma_0}) \rightarrow 1.
\end{align}
Let $\Omega_{\bal}$ be the stabilizer of $\bal$ in $\bW$. Then $\Omega_{\bal}$ maps isomorphically to $X^*(Z(\hat G)^{\Gamma_0})$ and we have a $\sigma$-equivariant semi-direct product decomposition
\[\bW \cong \bW_{\af} \rtimes \Omega_\bal.\]

Let $\bl$ be the length function on $\bW$. Then $\bl(s) = 1$ for all $s \in \bBS$ and $\Omega_\bal$ is the set of elements of length 0 in $\bW$.

\subsection{Affine Weyl group over $F$}\label{sec:WF}
Let $\al = \bal^{\sigma}$ and let $I$ be the Iwahori subgroup of $G(F)$ associated to $\al$. Then $I = \bI^{\sigma}$. Let $M = Z_{G}(A)$ and $M(F)_1$ be the unique parahoric subgroup of $M(F)$. We may identify $M(F)_1$  with the kernel of the Kottwitz homomorphism $M(F) \rightarrow X^*(Z(\hat M)^{\Gamma_0})^{\sigma}$. Let $W= N_{G}(A)(F)/M(F)_1$ denote the Iwahori-Weyl group of $G(F)$ with length function $l$. 


By \cite[Lemma 1.6]{Ri}, we know that $W \cong N_{G}(S)(F)/T(F)_1$. 
The semi-direct product decomposition of $\bW$ in \eqref{IWGSDP} is $\sigma$-equivariant and yields a decomposition
\[W \cong {\bW}_{\af}^{\sigma} \rtimes \Omega_{\bal}^{\sigma}.\]
Let $W_{\af} = \bW_{\af}^{\sigma}$ and let $\BS$ be the set of reflections through the walls of $\al$. Then $(W_\af, \BS)$ is a Coxeter system. The group $\Omega_\al$, which is the stabilizer of the alcove $\al$, is isomorphic to $\Omega_{\bal}^{\sigma}$ and is the set of length 0 elements is $W$. 

\subsection{Representatives of affine simple reflections}

Let $\Delta \subset \Phi_\af(G,A)$ be the set of affine roots such that the corresponding vanishing hyperplanes form the walls of $\al$.
Let $\{x_\ba\;|\;  \ba \in \breve\Phi(G,S)\}$ be the pinning fixed in the preceding section. We briefly recall its definition. Let $U_\ba$ be the root subgroup of the root $\ba$. Let $\tilde a \in \tilde\Phi(G,T)$ be such that $\tilde a|_S = \ba$. Let $\bF_\ta$ be the subfield of $\tF$ corresponding to the stabilizer of $\ta$ in $\Gal(\tF/\bF)$.  When $2\ba$ is not a root, we have $x_\ba: \Res_{\bF_{\ta}/\bF}\BG_a \xrightarrow{\cong}   U_\ba$. 
If $2\ba$ is a root, let $\ta, \ta' \in \tilde\Phi(G,T)$ such that $\ta, \ta'|_S =\ba$ and $\ta+\ta'$ is a root. let $H_0(\bF_\ta, \bF_{\ta+\ta'}) = \{(u,v) \in \bF_\ta \times \bF_\ta\;|\; u \cdot \gamma_0(u) = v+\gamma_0(v)\}$, where $\gamma_0$ is the non-trivial $\bF_{\ta+\ta'}$-automorphism of $\bF_\ta$. We have $$x_\ba:  \Res_{\bF_{\ta+\ta'}/\bF} H_0(\bF_\ta, \bF_{\ta+\ta'})\xrightarrow \cong U_\ba.$$

For any $\ta \in \tilde\Delta_0$, let 
\begin{align}\label{tilderep}
n_{s_\ta}:=x_\ta(1) x_{-\ta}(1) x_{\ta}(1).
\end{align}

\subsubsection{} Let $\ba \in \breve \D_0$ be such that $2\ba$ is not a root. Set
\begin{align}\label{Rep1}
n_{s_\ba} := x_\ba(1)x_{-\ba}(1)x_\ba(1).
\end{align}

 Let $\ba \in \breve \D_0$ be such that $2\ba$ is a root. By \cite[ Chapter V, \S 4,  Proposition 7]{Ser79}, there exists $c \in \bF_\ba$ such that $c \gamma_0(c)=2$. Set \begin{equation}\label{Rep2'}
    n_{s_\ba} = x_\ba(c,1) x_{-\ba}(c,1)x_\ba(c,1).
\end{equation}

By \cite[\S 4.1.11]{BT2}, we have 
\begin{align}\label{Rep2}
n_{s_\ba}= \prod n_{s_\ta}^{-1} n_{s_{\ta'}}n_{s_{\ta}}^{-1}.
\end{align}
where the product is indexed by the family of sets $\{\ta, \ta'\}$ with $\ta, \ta' \in \tilde\Phi(G,T)$ such that $\ta+\ta'$ is a root and $\ta|_S =\ta'|_S = \ba$.

A direct calculation shows that 
\begin{align}\label{eq:rfsr2}
    n_{s_\ba}^2 =\begin{cases} \ba^\vee(-1), & \text{ if $2\ba$ is not a root}; \\ 1, & \text{ if $2\ba$ is a root}.\end{cases}
\end{align}
Note that if $2\ba$ is a root, then $\ba^\vee/2$ is a coroot, and $\ba^\vee(-1) = (\frac{\ba^\vee}{2}(-1))^2 = 1$, so the formula above simply says $n_{s_\ba}^2 = \ba^\vee(-1)$ whether or not $2\ba$ is a root.
We introduce the following notation. For a root $\bb \in \Phi(G,S)$, define
\begin{align*}
    \bb_* = \begin{cases}
        \frac{\bb}{2} & \text{ if $\frac{\bb}{2}$ is a root}\\[5pt]
        \bb & \text{ otherwise. }
    \end{cases}
\end{align*}
\subsubsection{}\label{sec:rasr}  Let $\ba \in \breve\Delta \backslash \breve\Delta_0$ and let $\bb \in \breve\Phi(G,S)$ be the gradient of $\ba$. Fix $x_\bb$ and  $n_{s_\bb}$ as in the preceding section. Note that $\bb^\vee, \bb_*^\vee  \in X_*(T_{\Sc})_{\Gamma_0} \hookrightarrow X_*(T)_{\Gamma_0}$. Let $\tb_* \in X^*(T_{\Sc})$ be such that $\tb_*|_S = \bb_*$. Then its dual $\tb_*^\vee \in X_*(T_{\Sc})$ and  $\pr(\tb_*^\vee) = \bb^\vee$. Let  $\varpi_\tF$ be a uniformizer of $\tF$. Define $n_{\bb^\vee} = \Nm_{\tF/\bF} \tb_*^\vee(\varpi_\tF)$. Then $n_{\bb^\vee} \in T_\Sc(\bF)$. Note that  $n_{\bb^\vee}= \Nm_{\bF_{\tb_*}/\bF} \tb_*^\vee(\varpi_{\bF_{\tb_*}})$  where $\varpi_{\bF_{\tb_*}} = \Nm_{\tF/\bF_{\tb_*}} \varpi_\tF $. Define \begin{align}\label{def:affinerep}
    n_{s_\ba} = n_{\bb^\vee} \cdot  n_{s_{\bb}} 
\end{align}

By \cite[Lemma 4.2]{Gan24}, the element $n_{s_\ba}$ defined in \eqref{def:affinerep} lies in $N_G(S)(\bF)$ and the image of $n_{s_\ba}$ in $\bW_\af$ is $s_\ba$.
\begin{theorem}[Section 4 and 5 of \cite{Gan24}]\label{thm:MTGan24}
Let $G$ is a connected, reductive group over $F$. There exists a set of representatives $\{n_{s_\ba}\;|\; \ba \in \breve\Delta\}$ such that the subset $\{n_{s_\ba}\;|\; \ba \in \CX\}$ is $\sigma$-stable for each $\sigma$-orbit $\CX \subset \breve\Delta$ with $\bW_\CX$ finite. 
    \begin{enumerate}
\item If $G_\bF^\der$ does not contain a simple factor of even unitary type, this set of representatives satisfies all the Coxeter relations.
\item If $G_\bF^\der$ does not contain a simple factor of odd unitary type, then $n_{s_\ba}^2 = \bb^\vee(-1)$ for all $\ba \in \breve\Delta$ where $\bb$ is the gradient of $\ba$. 
\item If $G_\bF^\der$ does not contain a simple factor of unitary type, then the subgroup $\breve\CT_{\af} = \langle n_{s_\ba}\;|\; \ba \in \breve\Delta\rangle \leq N_G(S)(\bF)$ yields a Tits group of $\bW_\af$ over $\bF$ and $\CT_\af = \breve\CT_\af^\sigma$ is a Tits group of $W_\af$ over $F$.
\end{enumerate} 

\end{theorem}
\subsubsection{Some recollections on Theorem \ref{thm:MTGan24}}\label{sec:proofRem} Some observations in the proof of this theorem will be used in the proof of Theorem \ref{thm:KazNormalizers}, so we recall these. We may and do assume that $G$ is almost $F$-simple and $G_\bF$ is almost $\bF$-semisimple.  Fix a Chevalley-Steinberg system $\{x_\tb\;|\; \tb \in \tilde\Phi(G,T)\}$ that is compatible with the action of $\Gal(\tF/\bF)$. This then yields a system $\{x_\bb\;|\; \bb \in \breve\Phi(G,S)\}$.    Let $\CX$ be a $\s$-orbit in $\breve\Delta$ such that $\bW_\CX$ is finite. Fix $\ba \in \CX$ and let $\bb$ be the gradient of $\ba$. 
We have two possibilities.\\\\
\noindent (I) Suppose $\bb_*  = \bb$, that is $2\bb_*$ is not a root.  Let $m_{\varpi_{\bF_\tb}}: \BG_a \rightarrow  \BG_a$ denote $\bF_\tb$-morphism given by multiplication by $\varpi_{\bF_\tb}$, where $\varpi_{\bF_\tb}$ is as in Section \ref{sec:rasr}. Define $x_{\ba}:= x_{\bb} \circ\Res_{\bF_\tb/\bF} m_{\varpi_{\bF_\tb}}$ for $\ba \in \breve\Delta \backslash \breve\Delta_0$, and $x_\ba = x_\bb$ for $\ba \in \breve\Delta_0$. Note that $x_{\ba}$ is a $\bF$-isomorphism from $\Res_{\bF_\tb/\bF} \BG_a$ to $U_{\bb}$.  Further, $n_{s_\ba} = x_\ba(1) x_{-\ba}(1) x_\ba(1) \forall \ba \in \breve\Delta$. Let $k = \# \CX$. The proof in \cite[Proposition 5.1]{Gan24} shows that there exists $u \in \fkO_{\bF_\tb}^\times$ such that $\sigma^k(x_\ba(u)) = x_\ba(u)$. In fact, let $r$ be such that
\begin{align*}\label{xabf}
x_{\ba}(\fkO_{\bF_\tb}) = U_{\bb}(\bF)_{v,r},\;\; x_{\ba}(\fkp_{\bF_\tb}) = U_{\bb}(\bF)_{ v, r+}
\end{align*} 
The key step of the proof is to observe that \[U_\bb(\bF)_{v,r+}^{\sigma^k}  \subsetneq U_\bb(\bF)_{v,r}^{\sigma^k}.\]
Then, for any $u^\star \in U_\bb(\bF)_{v,r}^{\sigma^k}\backslash U_\bb(\bF)_{v,r+}^{\sigma^k}$ and $u= x_\ba^{-1}(u^*)$, we have $\sigma^k(x_\ba(u)) = x_\ba(u)$. Further, $u \in \fkO_{\bF_\tb}^\times$. Now, define $x_\ba^\star = x_\ba \circ m_u$ and consider the pinning $\{x_\ba^\star, \sigma \circ x_\ba^\star, \cdots \sigma^{k-1} \circ x_\ba^\star\}$. Then $x_\ba^\star(1) = x_\ba(u)$ and $x_{-\ba}^\star(1) = x_{-\ba}(u^{-1})$. For $\bc \in \CX$, let $n_{s_\bc}^\star = x_\bc^\star(1) x_{-\bc}^\star(1) x_\bc^\star(1)$. Then the set $\{n_{s_\bc}^\star\;|\; \bc \in \CX\} = \{n_{s_\ba}^\star, \sigma(n_{s_\ba}^\star), \cdots, \sigma^{k-1}(n_{s_\ba}^\star)\}$ is $\sigma$-stable. \\\\
\noindent (II) Suppose $\bb_*  \neq \bb$, that is $2\bb_*$ is a root. In this case, the key point is that $G$ is iteslf quasi-split over $F$ and $\sigma$ stabilizes the sets $\breve\Delta_0$ and $\breve\Delta\backslash \breve\Delta_0$. Hence, we may and do assume that the Chevalley-Steinberg system  $x_\tc: \BG_a \rightarrow U_\tc$, for $\tc \in \tilde\Delta_0$, has the property that
$\gamma \circ x_\tc \circ \gamma^{-1} = x_{\gamma \cdot \tc}$ for any $\gamma \in \Gamma$. Let $n_{s_{\tc}}$ be the elements defined using this pinning as in \eqref{tilderep}. Note that \begin{align}\label{eq:GammaSteq}
    \gamma(n_{s_{\tc}}) = n_{s_{\gamma (\tc)}}
\end{align} 
for all $\gamma \in \Gamma$ and for all $\tc \in \tilde\Phi(G,T)$ whose restriction to $A$ is non-divisible.
Let $\{n_{s_\ba}\;|\; \ba \in \breve\Delta_0\}$ be the representatives  in \eqref{Rep1} and  \eqref{Rep2}. It follows from \eqref{eq:GammaSteq} that $\gamma(n_{s_{\ba}}) = n_{s_{\ba}}$ for any  $\gamma \in \Gamma_0$ and hence  $\sigma(n_{s_{\ba}}) = n_{s_{\sigma(\ba)}}$ for all $\ba \in \breve\Delta_0$. 
It remains to choose $\{n_{s_\ba}\;|\; \ba \in \breve\Delta \backslash \breve\Delta_0\}$ such that $\sigma(n_{s_\ba}) = n_{s_{\sigma(\ba)}}$ for all $\ba \in \breve \Delta \backslash \breve\Delta_0$. We write $n_{s_\ba} = n_{\bb^\vee} n_{s_{\bb}}$ (see Section \ref{sec:rasr}) where $n_{s_\bb}$ is chosen using the Chevalley-Steinberg system above and where $n_{\bb^\vee}$ as follows. Note that the torus $T_\Sc$ is induced, $T_{\Sc}  = \Res_{L/F} \BG_m^n$ for a finite separable extension $L/F$. Let $\varpi_L$ be a uniformizer of $L$ and $\varpi_\tF$ a uniformizer of $\tF$ such that $\Nm_{\tF/L\bF} \varpi_\tF = \varpi_L$. The discussion in \cite[Section 5.0.1]{Gan24}  says that for a suitable $\tilde\lambda \in X_*(T_\Sc)$ such that $\pr(\tilde\lambda) = \bb^\vee$, the element $n_{\bb^\vee} = \Nm_{\tF/\bF} \tilde\lambda(\varpi_\tF)$  has the property that
\begin{align}\label{sstablebbd}
    \sigma(n_{\bb^\vee}) = n_{\sigma(\bb^\vee)}.
\end{align} 
Also using equation \eqref{eq:GammaSteq}, we have 
\begin{align}\label{sstablerep}
    \sigma(n_{s_\bb}) = n_{\sigma(s_\bb)}
\end{align}
Combining \eqref{sstablebbd} and \eqref{sstablerep}, we have $\sigma(n_{s_{\ba}}) = n_{s_{\sigma(\ba)}}$ for all $\ba \in \breve\Delta$. So the set $\{n_{s_\ba}\;|\; \ba \in \breve\Delta\}$ is $\sigma$-stable. 

\subsection{Representatives of the elements of $\bW_\af$}\label{sec:AffineRepsOrdered} Suppose $G$ is a connected, reductive group over $F$. Using Theorem \ref{thm:MTGan24}, we may fix a set of representatives $\{n_{s_\ba}\;|\; \ba \in \breve\Delta\}$ that is $\sigma$-stable. We do this now, once and for all. When $G_\bF^{\der}$ does not have a simple factor of unitary type, this set of representatives satisfy all the Coxeter relations over $\bF$ and the subgroup $\breve \CT_\af$ of $N_G(S)(\bF)$ generated these representatives yields a Tits group of $\bW_\af$. Given $\bw \in \bW_\af$, let $\bs_{i_1} \cdots \bs_{i_n}$ be a reduced expression for $\bw$. While $\bw$ does not depend on the choice of reduced expression (since $\bW_\af$ is a Coxeter group), the fact that there are cases where $\{n_{s_\ba}\;|\; \ba \in \breve\Delta\}$ do not satisfy all the Coxeter relations implies that one cannot define $n_\bw$ using a reduced expression for $\bw$ unambiguously. 

For each $\bw \in \bW_\af$, fix an ordered tuple $r_\bw:= (\bs_{i_1}, \cdots, \bs_{i_n})$ such that $\bs_{i_1}\cdots \bs_{i_n}$ is a reduced expression of $\bw$.  Define $n_{r_\bw} = n_{\bs_{i_1}} \cdots n_{\bs_{i_n}}$. Let $\bR_\af = \{n_{r_\bw}\;|\; \bw \in \bW_\af\}$. 
\begin{remark}
     Consider the subset $\{n_{s_\ba}\;|\; \ba \in \breve\Delta_0\}$. This subset is of course not necessarily $\sigma$-stable, but these elements satisfy all the Coxeter relations (we note here that only the Coxeter relations that involve $n_{s_\ba}, \ba \in \breve\Delta \backslash \breve\Delta_0$, may fail to hold, and this too happens only when $G_\bF^\der$ contains a simple factor of even unitary type). Consider the group $\breve\CT_0 = \langle n_{s_\ba}\;|\; \ba \in \breve\Delta_0\rangle \leq N_G(S)(\bF)$. This is a Tits group of $\bW_0$ over $\bF$ (see \cite[Section 5.1]{GH23}). 
\end{remark}


\subsection{Representatives of the elements of $\Omega_\bal$}\label{sec:RepsOmega} Recall that $\Omega_\bal \hookrightarrow \bW \cong X_*(T)_{\Gamma_0} \rtimes \bW_0$, so we may write $\btau \in \Omega_\bal$ as $\btau = t_\blambda \bw$ where $\blambda \in X_*(T)_{\Gamma_0}, \bw \in \bW_0$. Let $n_{\btau} = n_{\blambda}n_\bw$ where $n_\blambda$ is as in Section \ref{sec:torusreps} and $n_\bw \in \breve\CT_0$. 

\subsection{The main theorem}
\begin{lemma}\label{lem:Tmnormal} Let $G$ be a connected, reductive group over $F$, $A$ a maximal $F$-split torus in $G$, $S$  a maximal $\bF$-split $F$-torus containing $A$, $T = Z_G(S)$.  Then $T_n$ is a normal subgroup of $N_G(S)(F)$.
\end{lemma}
\begin{proof} This is clear from the fact that the   minimal congruent filtration $
\{T_n\}_{n \geq 0}$  is functorial (see \cite{YuS} and \cite[Definition 7.2.2 and Proposition B.10.10]{KP23}. 
\end{proof}

\begin{lemma}\label{lem:WW'}
    Let $G$ be a connected, reductive group over $F$, $A$ a maximal $F$-split torus in $G$, $S$  a maximal $\bF$-split $F$-torus containing $A$, $T = Z_G(S)$. Let $n \geq 1$ and assume that $G$ splits over an at most $n$-ramified extension of $F$. Let $F'$ be at least $n$-close to $F$ with isomorphism of truncated data $\psi_n:\Tr_n(F) \rightarrow \Tr_n(F')$. Let $(G', T', S', A')$ be the corresponding data over $F'$. Then we have isomorphisms $\bW_\af \cong \bW_\af'$, $\Omega_\bal \cong \Omega_{\bal'}$ which induces the isomorphism $\bW \cong \bW'$. Further, all these isomorphisms are $\sigma$-equivariant and induce isomorphisms  $W_\af \cong W_\af'$, $\Omega_\al \cong \Omega_{\al'}$, and $W \cong W'$. 
\end{lemma}
\begin{proof}
    By \cite[Proposition 4.4]{Gan18}, we have that $\breve \Phi(G,S) \cong \breve \Phi_(G',S')$,  $\breve \Phi_\af(G,S) \cong \breve \Phi_\af(G',S')$ and that the isomorphism $\breve \CA_n: \CA(S,\bF) \rightarrow \CA(S', \bF')$ is a simplicial isomorphism. From this, it follows that $\bW_0 \cong \bW_0'$. Further, the action of $\bW_0$ on $X_*(T)_{\Gamma_0}$ is compatible with the action of $\bW_0'$ on $X_*(T')_{\Gamma_0}'$. Hence $\bW \cong \bW'$ and this restricts to an isomorphism $\bW_\af \cong \bW_\af'$. Further $\Omega_\bal \cong X_*(T)_{\Gamma_0}/X_*(T_\Sc)_{\Gamma_0} \cong X_*(T')_{\Gamma_0'}/X_*(T'_\Sc)_{\Gamma_0'} \cong \Omega_{\bal'}$. Note that the action of $\Omega_\bal$ on $\bW_\af$ is compatible with the action of $\Omega_{\bal'}$ on $\bW_\af'$. Hence the isomorphism $\bW\cong \bW'$ constructed above is compatible with the semi-direct product decomposition \[\bW \cong \bW_\af \rtimes \Omega_\bal \cong \bW_\af' \rtimes \Omega_{\bal'} \cong \bW'.\] Since all the isomorphisms in the preceding equation are $\sigma$-equivariant and the semi-direct product above is also $\sigma$-equivariant, we get the required isomorphisms over $F$. 
\end{proof}
\begin{lemma}\label{lem:TmW0}
The isomorphism $\breve\CT_n:T(\bF)/\bT_n \rightarrow T'(\bF')/\bT'_n$ is $\bW$-equivariant. 
\end{lemma}
\begin{proof}
It suffices to prove that $\breve\CT_n$ is $\bW_0$-equivariant. Suppose $\bt \in T(\bF), \bt' \in T'(\bF')$ with $\bt \leftrightarrow_n \bt'$. Let $\ba \in \breve\Delta_0$. We claim that $s_\ba(\bt) \leftrightarrow_n s_\ba(\bt')$. It suffices to prove this claim for $\bt \in T(\bF)_b$ using Theorem \ref{thm:KazTori}(1) and the fact that the action of $\bW_0$ on $X_*(T)_{\Gamma_0, tf}$ agrees with the action of $\bW_0$ on $X_*(T')_{\Gamma_0', tf}$.   Note that if $\tilde t \in T(\tilde F)$ is such that $\Nm_{\tF/\bF} \tilde t = \breve t$, and if $\tilde t \leftrightarrow_{r(m+h)} \tilde t'$, then the functoriality of the Chai-Yu isomorphism (see \cite[Section 1B]{Gan24A}) implies that $ \breve t' \leftrightarrow_n \breve t \leftrightarrow_n Nm_{\tF'/\bF'} \tilde t'$. Now, to prove that $s_\ba(\bt) \leftrightarrow_n s_\ba(\bt')$, it suffices to see that $s_\ba(\tilde t) \leftrightarrow_{r(m+h)} s_\ba(\tilde t')$, but this is clear. This finishes the proof of the lemma.
\end{proof}
\begin{theorem}\label{thm:KazNormalizers}
    Let $G$ be a connected, reductive group over $F$, $A$ a maximal $F$-split torus in $G$, $S$  a maximal $\bF$-split $F$-torus containing $A$, $T = Z_G(S)$. Let $e\geq 1$ be as in Theorem \ref{MTCY} and let $F'$ be at least $e$-close to $F$ with isomorphism of truncated data $\psi_e:\Tr_e(F) \rightarrow \Tr_e(F')$. Then there exist set-theoretic sections $\bar \fks:\bW\rightarrow N_G(S)(\bF)/\bT_n$ and $\bar \fks':\bW \rightarrow N_{G'}(S')(\bF')/\bT_n'$ of $p$ and $p'$ respectively, such that 
\begin{enumerate}
\item with $\psi = Inn \circ \bar \fks$ and $\psi' = Inn \circ \bar \fks'$ from $\bW  \rightarrow Aut(T(\bF)_1/\bT_n)$ as set-theoretic maps, we have $\psi = \psi'$,
\item with $\chi, \chi': \bW \times \bW   \rightarrow T(\bF)_1/\bT_n$ given by $\chi(\bw_1,\bw_2) = \bar \fks(\bw_1\bw_2)\bar \fks(\bw_2)^{-1} \bar \fks(\bw_1)^{-1}$ and $\chi'(\bw_1, \bw_2) = \bar \fks'(\bw_1\bw_2)\bar \fks'(\bw_2)^{-1} \bar\fks'(\bw_1)^{-1}$, we have $\chi = \chi'$.
\item the map $\breve \CN_n: N_G(S)(\bF)/\bT_n \xrightarrow{\cong} N_{G'}(S')(\bF')/\bT_n', \bt\bar \fks(\bw)\mapsto \bt'\bar\fks'(\bw')$ where $t\leftrightarrow_{n} t', w \leftrightarrow_n w'$ is a $\sigma$-equivariant group isomorphism that makes the following diagram commute.
    \[
\begin{tikzcd}
   1\arrow [r]& T(\bF)_1/\bT_n \arrow[d, "\breve \CT_n"] \arrow[r, "i"] & N_G(S)(\bF)/\bT_n \arrow[d, "\breve \CN_n"] \arrow[r, "p"] & \bW \arrow[d, "\breve \CW_n"] \arrow[r, ""] & 0 \\
   1\arrow [r]& T'(\bF')_1/\bT_n' \arrow[r, "i"] & N_{G'}(S')(\bF')/\bT'_n \arrow[r, "p'"] & \bW' \arrow [r] & 0
\end{tikzcd}
\]
\end{enumerate}

Consquently the isomorphism $\breve \CN_n$ yields an isomorphism of groups \[\CN_n: N_G(S)(F)/T_n \xrightarrow{\cong} N_{G'}(S')(F')/T_n'\] and the following diagram is commutative. 
\[
\begin{tikzcd}
   1\arrow [r]& T(F)_1/T_n \arrow[d, "\CT_n"] \arrow[r, "i"] & N_G(S)(F)/T_n \arrow[d, "\CN_n"] \arrow[r, "p"] & W \arrow[d, "\CW_n"] \arrow[r, " "] & 0 \\
   1\arrow [r]& T'(F')_1/T_n' \arrow[r, "i"] & N_{G'}(S')(F')/T'_n \arrow[r, "p'"] & W' \arrow [r] & 0
\end{tikzcd}
\]
    
\end{theorem}

\begin{proof}
    
Let $\breve \CT_n$ be the isomorphism in Theorem \ref{MTCY} and $\breve \CW_n$ the isomorphism of Lemma \ref{lem:WW'}. 

We first prove this theorem over $\bF$. For this, we need to prove that the group extensions
\[
\begin{tikzcd}
 & N_G(S)(\bF)/\bT_n\arrow[dr,"p"] \\
1\rightarrow T(\bF)_1/\bT_n \arrow[ur] \arrow[dr] && \bW \rightarrow 1\\
&N_{G'}(S')(\bF')/\bT_n'\arrow[ur,"p'"]
\end{tikzcd}
\]
are equivalent (we have identified the groups $T(\bF)_1/\bT_n$ and $T(\bF')_1/\bT_n'$ via $\breve \CT_n$, and similarly for $\breve \CW_n$).

To do this, it suffices to show that there exist set-theoretic sections $\bar \fks:\bW\rightarrow N_G(S)(\bF)/\bT_n$ and $\bar \fks':\bW \rightarrow N_{G'}(S')(\bF')/\bT_n'$ of $p$ and $p'$ respectively, such that 
\begin{enumerate}[(i)]
\item with $\psi = Inn \circ \bar \fks$ and $\psi' = Inn \circ \bar \fks'$ from $\bW  \rightarrow Aut(T(\bF)_1/\bT_n)$ as set-theoretic maps, we have $\psi = \psi'$,
\item with $\chi, \chi': \bW \times \bW   \rightarrow T(\bF)_1/\bT_n$ given by $\chi(\bw_1,\bw_2) = \bar \fks(\bw_1\bw_2)\bar \fks(\bw_2)^{-1} \bar \fks(\bw_1)^{-1}$ and $\chi'(\bw_1, \bw_2) = \bar \fks'(\bw_1\bw_2)\bar \fks'(\bw_2)^{-1} \bar\fks'(\bw_1)^{-1}$, we have $\chi = \chi'$.
\end{enumerate}

We now construct the (set-theoretic) section $\fks:\bW\rightarrow N_G(S)(\bF)$.

Fix a Chevalley-Steinberg system $\{x_\tb\;|\; \tb \in \tilde\Phi(G,T)\}$ that is compatible with the action of $\Gal(\tF/\bF)$. This then yields a system $\{x_\bb\;|\; \bb \in \breve\Phi(G,S)\}$. As explained in Section \ref{sec:proofRem}, we get a set of representatives $\{n_{s_\ba}^\star\;|\; \ba \in \breve\Delta\}$ that is $\sigma$-stable for each $\sigma$-stable orbit $\CX \subset \breve\Delta$.

Set $\fks(s_\ba) = n_{s_\ba}^\star,\, \ba \in \breve \Delta$.



For each $\bw \in \bW_\af$, fix an ordered tuple $r_\bw:= (\bs_{i_1}, \cdots, \bs_{i_n})$ such that $\bs_{i_1}\cdots \bs_{i_n}$ is a reduced expression of $\bw$.  Set $s(\bw) = n_{r_\bw} = n_{\bs_{i_1}}^* \cdots n_{\bs_{i_n}}^*$ (see Section \ref{sec:AffineRepsOrdered}).

It remains to define $\fks(\btau)$ for $\btau \in \Omega_\bal$. Consider the subset $\{n_{s_\ba}^*\;|\; \ba \in \breve\Delta_0\}$. 
Write $\btau \in \Omega_\bal$ as $\btau = t_\blambda \bw$ where $\blambda \in X_*(T)_{\Gamma_0}, \bw \in \bW_0$. Let $\fks(\btau) = n_{\btau} = n_{\blambda}n_\bw^*$ as in Section \ref{sec:RepsOmega}. 

We have constructed a section $\fks: \bW \rightarrow N_G(S)(\bF)$. Define $\bar \fks$ be the map $\fks$ composed with the natural projection $N_G(S)(\bF)\rightarrow N_G(S)(\bF)/\bT_n$.

Now, we explain how to construct the section $\fks': \bW \rightarrow N_{G'}(S')(\bF')$. From the Chevalley-Steinberg system $\{x_\tb\;|\; \tb \in \tilde\Phi(G,T)\}$, we obtain a system $\{x_\tb'\;|\; \tb \in \tilde\Phi(G', T')\}$ that is compatible with the action of $\Gal(\tF'/\bF')$ and with $\Del_n$. This then yields a system $\{x_\bb\;|\; \bb \in \breve\Phi(G',S')\}$. Let $\varpi_{\tF'}$ be a uniformizer of $\tF'$ such that $\varpi_\tF \mod \fkp_\tF^{rm} \mapsto \varpi_{\tF'} \mod \fkp_{\tF'}^{rm}$. We obtain a pinning $\{x_\ba\;|\; \ba \in \breve\Delta\}$.  Fix a $\sigma'$-stable orbit $\CX \in \breve\Delta$ and $\ba \in \CX$. Let $\bb$ be the gradient of $\ba$. Suppose $\bb_* \neq \bb$. Let $u, u^\star$ be as in Case (I), Section \ref{sec:proofRem}. Note that via $\Del_n$, we have an isomorphism
\begin{align}\label{eq:rootisoDelm}
    U_\bb(\bF)_{v,r}^{\sigma^k}/ U_\bb(\bF)_{v,r+}^{\sigma^k} \cong U'_\bb(\bF')_{v',r}^{\sigma'^k}/ U'_\bb(\bF')_{v',r+}^{\sigma'^k}.
\end{align}
Let $u'^\star \in U'_\bb(\bF')_{v',r}^{\sigma'^k}$ be such that $ u^\star \mod U_\bb(\bF)_{v,r+}^{\sigma^k} \mapsto u'^\star \mod  U'_\bb(\bF')_{v',r+}^{\sigma'^k}$ via \eqref{eq:rootisoDelm} and let $u' = x_\ba^{-1}(u'^\star)$. Note that $\sigma'^k(x_\ba'(u') = x_\ba'(u')$. Following the arguments in Section \ref{sec:proofRem},  this yields a set of representatives $\{n_{s_\ba}'^\star\;|\; \ba \in \breve\Delta\}$ that is $\sigma$-stable for each orbit $\CX$ with $W_\CX$ finite. Next, suppose $\bb_* \neq \bb$. Let $\varpi_\tF$ be \textit{the} uniformizer as in Case (II), Section \ref{sec:proofRem} and let $\varpi_{\tF'}$ uniformizer of $\tF'$ with $\varpi_{\tF} \mod \fkp_\tF^{rm} \mapsto \varpi_{\tF'} \mod \fkp_{\tF'}^{rm}$. We accordingly get a set of representatives $\{n_{s_\ba}'^*\;|\; \ba \in \breve\Delta\}$ that is $\sigma'$-stable. Now, define $\fks'(s_\ba) = n_{s_\ba}'^*$. Similarly, for $\bw \in \bW_\af$, define $\fks'(\bw) = n_{r_\bw}'^* = n_{\bs_{i_1}}'^\star \cdots n_{\bs_{i_n}}'^\star$. Also $s'(\btau), \btau \in \Omega_\bal$ is defined completely analogously.

Let us prove that the sections $\bar \fks$ and $\bar \fks'$ constructed above satisfy (i) and (ii). (i) is clear from Lemma \ref{lem:TmW0}. For (ii), since a product of reduced words may not be reduced, and we need to show that ${n_{s_\ba}^*}^2 \leftrightarrow_n {n_{s_\ba}'^*}^2$ and that $\bw {n_{s_\ba}^*}^2  \bw^{-1} \leftrightarrow_n \bw {n_{s_\ba}'^*}^2 \bw^{-1}$ for all $\ba \in \breve\Delta$ and $\bw \in \bW$. The first part of the follows from \cite[Section 4.5]{Gan24}, and the second part follows from Lemma \ref{lem:TmW0}. 

To prove the isomorphism over $F$, we may and do assume that for each $\sigma$-stable orbit $\CX \in \breve\Delta$, the group $\bW_\CX$ is finite. We claim that $\breve \CN_n$ is $\sigma$-equivariant. Let $\bn = \bt \fks(\bw) \in N_G(S)(\bF)$ with $\bt \in T(\bF)_1$ and $\bw \in \bW$. Write $\fks(\bw) = \fks(\btau)\fks(\bw_\af) = n_{\breve \lambda} n_{\bw_0}^*n_{r_{\bw_\af}}^*$ where $\bw = \btau \bw_\af = t_{\breve \lambda} \bw_0 \bw_\af$. With $\bt \leftrightarrow_n \bt'$ and $n_\blambda \leftrightarrow_n n_{\blambda}'$, it follows from the fact that $\breve \CT_n$ is $\sigma$-equivariant that $\sigma(\bt) \leftrightarrow_n \sigma'(\bt')$ and $\sigma(n_{\blambda}) \leftrightarrow_n \sigma'(n_{\blambda}')$. It remains to see that for $\bw \in \bW_\af$, 
\begin{align}\label{eq:sigmaWaf}
    \sigma(n_{r_\bw}^\star)\leftrightarrow_n \sigma'(n_{r_\bw}'^\star). 
\end{align} To justify this, we may and do assume that $G$ is almost $F$-simple. If $G_\bF$ does not contain a simple factor of even unitary type, then we do not need to fix an ordered tuple $r_\bw$ and can unambiguously talk about $n_\bw^\star$. Further, $\sigma(n_\bw^\star) = n_{\sigma(\bw)}^\star$, so \eqref{eq:sigmaWaf} holds obviously. If $G_\bF$ contains a simple factor of even unitary type and $\bw$ lies in the component of the affine Weyl group corresponding to this simple factor, then it follows easily from \cite[Section 4.5]{Gan24} that with $u = \sigma(n_{r_\bw}^\star) (n_{r_{\sigma(\bw)}}^\star)^{-1} \in T(\bF)_1$, $ u \leftrightarrow_n u'$ where $u'= \sigma'(n_{r_\bw}'^\star) (n_{r_{\sigma'(\bw)}'}^\star)^{-1}$, and hence \eqref{eq:sigmaWaf} holds again. 

This finishes the proof of the theorem.\end{proof}

\section{An Iwahori variant of the Kazhdan isomorphism}
\subsection{The Howe-Tits presentation}For each $w \in W$, let $m(w) \in N_G(S)(F)$ be a representative of $w$. 


Before stating the theorem, we first introduce some constants. 
For $\tau_1, \tau_2, \tau \in \Omega_\al$, 
\begin{align}
    c_{m(\tau_1), m(\tau_2)} &= m(\tau_1)m(\tau_2) m(\tau_1\tau_2)\i.
\end{align}
For $\tau \in \Omega_\al$ and $ s \in \BS$
\begin{align}
     c_{m(\tau), m(s)} &= m(\tau)m(s)m(\tau)\i m(\tau s\tau\i)\i
\end{align}
For  $s_1, s_2$ distinct elements of $\BS$ with $s_1\cdot s_2$ of order $k(s_1, s_2)$, let 
\begin{align}\label{cs}
    c_{m(s_1), m(s_2)} &= \underbrace{(m(s_1)m(s_2) \cdots)}_{ k(s_1, s_2) \text{ factors}}\underbrace{(m(s_2)m(s_1) \cdots)^{-1} }_{k(s_1, s_2) \text{ factors}}
\end{align}
Note that $c_{m(s_1), m(s_2)}=1$ when $G_\ad$ does not contain a wildly ramified quasi-split even unitary group as a simple factor. Also note that all the constants introduced above lie in $T(F)_1$.

Recall that the Tits' axiom (T3) (see \cite[\S 1.2.6]{BT1}) says that $m(s)Im(s)^{-1} \subset I \cup I m(s) I$. In particular, if $g \in I$ but $g \notin I\cap m(s)Im(s)^{-1}$, this axiom implies that $m(s)gm(s)\i \in Im(s)I$. Hence there exist $g_1, g_2$ in $I$ such that $m(s)g m(s)^{-1} =g_1 m(s) g_2$.  
We have the following theorem.

\begin{theorem}\label{thm:howe-tits} 
Let $\{m(w)\}_{w \in W}$ be as above. The Hecke algebra $\CH(G(F), I_n)$ has generators
\begin{enumerate}
\item $\mathbbm{1}_{I_n m(s) I_n}, s \in \BS$,
\item $\mathbbm{1}_{I_n m(\tau) I_n},\; \tau \in \Omega_\al$,
\item $\mathbbm{1}_{I_n g I_n}, g \in I$,
\end{enumerate}
subject to the following relations:
\begin{enumerate}[(A)]
\item \begin{enumerate}[(i)]
\item For $s_1, s_2$ distinct elements of $\BS$ with $s_1 \cdot s_2$ of order $k(s_1,s_2)$, 
\[ \underbrace{\mathbbm{1}_{I_n m(s_1) I_n}*\mathbbm{1}_{I_n m(s_2) I_n} *\cdots}_{k(s_1, s_2) \text{ factors}} = \mathbbm{1}_{I_n c_{m(s_1), m(s_2)} I_n}*\underbrace{\mathbbm{1}_{I_n m(s_2) I_n}*\mathbbm{1}_{I_n m(s_1) I_n} *\cdots.}_{k(s_1, s_2) \text{factors}} \]
\item For $s \in \BS$, $\mathbbm{1}_{I_n m(s) I_n} * \mathbbm{1}_{I_n m(s) I_n} * \mathbbm{1}_{I_n m(s)^2 I_n} = q^{\breve{l}(s)} \displaystyle{\sum_{x \in P_{s,n}/I_n} \mathbbm{1}_{I_n x I_n}}.$
\end{enumerate}
\smallskip
\item
\begin{enumerate}[(i)]

\item For $\tau_1, \tau_2 \in \Omega_\al$, $\mathbbm{1}_{I_n m(\tau_1) I_n} * \mathbbm{1}_{I_n m(\tau_2) I_n} = \mathbbm{1}_{I_n c_{m(\tau_1), m(\tau_2)} I_n}* \mathbbm{1}_{I_n m(\tau_1\tau_2) I_n}$. 
\item For $\tau \in \Omega_\al$ and $s \in \BS$, $$\mathbbm{1}_{I_n m(\tau) I_n} * \mathbbm{1}_{I_n m(s) I_n} *\mathbbm{1}_{I_n m(\tau\i) I_n} *  \mathbbm{1}_{I_n c_{m(\t), m(\tau\i)} I_n} = \mathbbm{1}_{I_n c_{m(\tau),m(s) }I_n}* \mathbbm{1}_{I_n m(\tau s \tau^{-1}) I_n}.$$
\item For $\tau \in \Omega_\al$ and $g \in I$, $$\mathbbm{1}_{I_n m(\tau) I_n} * \mathbbm{1}_{I_n g I_n} * \mathbbm{1}_{I_n m(\tau\i) I_n} *  \mathbbm{1}_{I_n (c_{m(\t), m(\tau\i)})\i I_n} = \mathbbm{1}_{I_n m(\tau)g m(\tau)\i I_n}.$$
\end{enumerate}
\smallskip
\item \begin{enumerate}[(i)]
\item $\mathbbm{1}_{I_n}$ is the identity element of $\CH(G(F), I_n)$.
\item For $g,g' \in I$, $\mathbbm{1}_{I_n g I_n}* \mathbbm{1}_{I_n g' I_n} = \mathbbm{1}_{I_n gg' I_n}.$
\item For $s \in \BS$ and for $g \in I \cap m(s)Im(s)^{-1}$, 
\[ \mathbbm{1}_{I_n m(s) I_n}* \mathbbm{1}_{I_n g I_n} = \mathbbm{1}_{I_n m(s)gm(s)^{-1} I_n} *  \mathbbm{1}_{I_n m(s) I_n}\]
\item For $s \in \BS$ and for $g \in I \backslash (I\cap m(s)Im(s)^{-1})$, let $g_1, g_2$ be elements of $I$ such that $m(s)g m(s)^{-1} =g_1 m(s) g_2$. Then 
\[ \mathbbm{1}_{I_n m(s) I_n}* \mathbbm{1}_{I_n g I_n} * \mathbbm{1}_{I_n m(s) I_n} * \mathbbm{1}_{I_n m(s)^{-2} I_n}= q^{\breve l(s)} (\mathbbm{1}_{I_n g_1 I_n} *  \mathbbm{1}_{I_n m(s) I_n}* \mathbbm{1}_{I_n g_2 I_n}).\]
\end{enumerate}
\end{enumerate}
\end{theorem}
\begin{proof}
    The proof given in \cite[Theorem 4.7]{GH23} works with straightforward modifications. 
\end{proof}
To prove a comparison theorem of these Hecke algebras over close local fields, we need to show that $C(iv)$ of the preceding theorem over $F$ (which is a relation obtained from Tits' axiom (T3)) implies a corresponding $C(iv)$ over the field $F'$. This is the goal of the next subsection.

\subsection{On Tits' axiom (T3)}\label{sec:T3}
\begin{lemma}\label{lem:conjCLF}
    Let $w \in W$  and let $m(w) \in N_G(S)(F)$ be a representative of $w$. Let $m(w)' \in N_{G'}(S')(F')$ such that $m(w) \leftrightarrow_n m(w)'$ as in Theorem \ref{thm:KazNormalizers}. Let $p_n: I/I_n \xrightarrow{\cong} I'/I_n'$ be the isomorphism in Theorem \ref{PGCLFI}. Let $I_w$ be the Iwahori subgroup attached to the alcove $w \cdot \al \subset \CA(A,F)$, and let $p_{w,n}: I_w/I_{w,n} \xrightarrow{\cong} I_w'/I_{w, m}'$. Then the following diagram is commutative. 
    \[
    \begin{tikzcd}
   I/I_n \arrow[d, "p_n"] \arrow[r, "\Ad(m(w))"] & I_w/I_{w,n} \arrow[d, "p_{w,n}"]  \\
    I'/I_n' \arrow[r, "Ad(m(w)')"] &  I'_w /I_{w,n}' 
\end{tikzcd}
\]

\begin{proof}
    It suffices to prove this lemma over $\bF$, that is, prove that the following diagram is commutative.
    \[
    \begin{tikzcd}
   \bI/\bI_n \arrow[d, "\breve p_n"] \arrow[r, "\Ad(m(w))"] & \bI_w/\bI_{w,n} \arrow[d, "\breve p_{w,n}"]  \\
    \bI'/\bI_n' \arrow[r, "Ad(m(w)')"] &  \bI'_w /\bI_{w,n}' 
\end{tikzcd}
\]
For this, it suffices to verify that the following diagrams 
     \[
\begin{tikzcd}
   T(\bF)_1/ \bT_n \arrow[d, "p_n"] \arrow[r, "\Ad(m(w))"] & T(\bF)_1/\bT_n \arrow[d, "p_{w,n}"]  \\
    T'(\bF')_1/\bT_n' \arrow[r, "Ad(m(w)')"] &  T'(\bF')_1/\bT_n'' 
\end{tikzcd}
;\;\; 
\begin{tikzcd}
   U_{\ba, \bal, 0}/U_{\ba, \bal, n} \arrow[d, "p_n"] \arrow[r, "\Ad(m(w))"] & U_{w\cdot \ba, w\cdot \bal,0}/U_{w\cdot \ba, w \cdot \bal, n} \arrow[d, "p_{w,n}"]  \\
    U_{\ba, \bal, 0}'/U_{\ba, \bal, n}' \arrow[r, "Ad(m(w)')"] &  U_{w\cdot \ba, w\cdot \bal,0}'/U_{w\cdot \ba, w \cdot \bal, n}'
\end{tikzcd}
\]
 are commutative for each $\ba \in \breve\Phi(G,S)$. This can be argued as in the proof of \cite[Proposition 6.2]{Gan18}. 
\end{proof}
    
\end{lemma}
\begin{proposition}\label{prop:T3}
    Let $w_1, w_2 \in W_\af$ and let $g \in I$. Using Tits' axiom (T3), write $m(w_1) g m(w_2) = g_1 m(w_3) g_2$ for $g_1, g_2 \in I$ and $w_3 \in W_\af$ (here $m(w_i)$ is a representative of $w_i$ with $p(m(w_i)) = w_i$). For $1 \leq i \leq 3$, let $m(w_i)' \in N_{G'}(S')(F')$ be such that $m(w_i) \leftrightarrow_n m(w_i)'$. Let $g', g_1', g_2' \in I'$ with $g \leftrightarrow_n g'$, $g_i \leftrightarrow_n g_i', i=1,2$. Then $I_n' m(w_1)'g' m(w_2)' I_n' = I_n g_1' m(w_3)'g_2'I_n'$. 
    \end{proposition}
    \begin{proof}
     It suffices to prove this proposition over $\bF$.

    We will induct on $\bl(\bw_2)$. Assume $\bw_2 = s_\bc$ for an affine simple root $\bc$. (T3) says $\bw_1 \bI s_\bc \subset \bI \bw_1 \bI \cup \bI \bw_1s_\bc \bI$. Let $\Psi'$ be the set of smallest indivisible affine roots such that $\bb(\bal)>0$. Then $\bI = (\prod_{\ba \in \Psi' \backslash \bc} U_\ba )T(\bF)_1 U_\bc$. Then $\bw_1 \bI s_\bc \subset\bI\bw_1 U_\bc s_\bc\bI$. Hence $m(\bw_1) g m(s_\bc) = g_1 m(\bw_1) u_\bc m(s_\bc) g_2$, for $g_1, u_\bc, g_2\in \bI$. Also, $m(\bw_1)' g' m(s_\bc)' = g_1' m(\bw_1)' u_\bc' m(s_\bc)' g_2'$, for $g_1', u_\bc', g_2'\in \bI$. By the previous lemma, $g_1 \leftrightarrow_n g_1', g_2 \leftrightarrow_n g_2', u_\bc \leftrightarrow_n u_\bc'$. 
    
    Suppose $\bw_1(\bc)>0$, then $\bw_1 U_\bc \bw_1^{-1} \subset \bI$. In this case, \[g_1m(\bw_1) u_\bc m(s_\bc) g_2 = g_1 m(\bw_1)u_\bc m(\bw_1)^{-1} m(\bw_1) m(s_\bc)g_2.\] Suppose $\bw_1(\bc)<0$. Consider $m(s_\bc)^{-1}u_\bc m(s_\bc)$. This element lies in $\bI \cup \bI s_\bc \bI$. If it lies in $\bI$, $g_1m(\bw_1) u_\bc m(s_\bc) g_2 = g_1m(\bw_1)m(s_\bc)m(s_\bc)^{-1} u_\bc m(s_\bc) g_2$.  In both these cases, $m(\bw)_1 g m(s_\bc) = g_3 m(\bw_1) m(s_\bc) g_4$ with $g_3 \leftrightarrow_ng_3'$ and $g_4 \leftrightarrow_ng_4'$ by the previous lemma. 

    Finally, suppose $\bw_1(\bc)<0$ and $m(s_\bc)^{-1}u_\bc m(s_\bc) \in \bI s_\bc \bI$. Note that $\bw_1 s_\bc(\bc)>0$. By Lemmas 3.1.3 and 3.2.8 of \cite{KP23}, we see that $ m(s_\bc)^{-1}u_\bc m(s_\bc) = u_{\bc,1} m(s_\bc)^{-1} u_{\bc_2}$ for unique  $u_{\bc,1}, u_{\bc, 2} \in \bI$, and it follows by inspection that $u_{\bc,1} \leftrightarrow_n u_{\bc,1}', u_{\bc, 2} \leftrightarrow_n u_{\bc, 2}'$. Now,
    \begin{align}\label{eqn:T3app}
        g_1m(\bw_1) u_\bc m(s_\bc) g_2 &= g_1m(\bw_1)m(s_\bc)m(s_\bc)^{-1} u_\bc m(s_\bc) g_2\\\nonumber
        & = g_1m(\bw_1)m(s_\bc) u_{\bc,1} m(s_\bc) u_{\bc_2}g_2\\\nonumber
        &= g_1(m(\bw_1)m(s_\bc) u_{\bc,1}m(s_\bc)^{-1} m(\bw_1)^{-1}) m(\bw_1) u_{\bc_2}g_2
    \end{align}
By the previous lemma, 
\[m(\bw_1)m(s_\bc) u_{\bc,1}m(s_\bc)^{-1} m(\bw_1)^{-1} \leftrightarrow_n m(\bw_1)'m(s_\bc)' u_{\bc,1}'m(s_\bc)'^{-1} m(\bw_1)'^{-1}.\]
Hence \[ m(\bw)_1 g m(s_\bc) = g_3 m(\bw_1)g_4,\;\;  m(\bw)_1' g' m(s_\bc)' = g_3' m(\bw_1)'g_4'\]
with $g_3 \leftrightarrow_n g_3'$ and $g_4 \leftrightarrow_n g_4'$. We have proved the following: given $\bw_1, \bw_2 \in \bW_\af$ and $g \in \bI$, there exist $g_3, g_4 \in \bI$ such that $m(\bw_1) g m(\bw_2) = g_3 m(\bw_3) g_4$ and with $g \leftrightarrow_ng', g_3\leftrightarrow_ng_3', g_4 \leftrightarrow_ng_4'$, we have $\bI_n' m(\bw_1)'g' m(\bw_2)' \bI_n' = \bI_n g_1' m(\bw_3)'g_2'\bI_n'$.  However, the same claim holds for any $g_1, g_2 \in \bI$ with  $m(\bw_1) g m(\bw_2) = g_1 m(\bw_3) g_2$, by the previous lemma. This finishes the case when $\bl(\bw_2)=1.$

Suppose the proposition holds for $\bl(\bw_2) = k-1$, that is we assume that for any $\bw_1 \in \bW_\af$ and $g \in I$, if $m(\bw_1) g m(\bw_2) = g_1 m(\bw_3) g_2$, then $\bI_nm(\bw_1)' g' m(\bw_2)'\bI_n = \bI_n g_1' m(\bw_3)' g_2'\bI_n$, with $g_i \leftrightarrow_n g_i'$ and $m(w_3) \leftrightarrow_n m(w_3)'$. Now, let $\bl(\bw_2) =k$. Write $\bw_2 = \bw_\heart s_\bc$, for a simple reflection $s_\bc$. 
Then 
\[ m(\bw_1) g m(\bw_2) = m(\bw_1) gh m(\bw_\heart) m(s_\bc), \;\; m(\bw_1)' g' m(\bw_2) = m(\bw_1) g'h' m(\bw_\heart)' m(s_\bc)',\]
for a suitable $ h \in T(\bF)_1 \subset \bI, h' \in T(\bF')_1\subset \bI'$ and $h \leftrightarrow_n h'$. Then
\[ m(\bw_1) gh m(\bw_\heart) m(s_\bc) = g_1 m(\bw_3) g_2 m(s_\bc) = \tilde g_1 m( \bw_4)\tilde g_2\]
and 
\[\bI_n'm(\bw_1)' g'h' m(\bw_\heart)' m(s_\bc)' \bI_n'= \bI_n' \tilde g_1' m(\bw_4)' \tilde g_2'\bI_n'\]
with $\tilde g_i \leftrightarrow_n\tilde g_i', i=1,2$ using induction hypothesis and the base case. This finishes the proof of the proposition over $\bF$, and hence also over $F$.
    
    \end{proof}

     \begin{corollary}\label{cor:T3}
    Let $g \in I \backslash I \cap m(s) I m(s)^{-1}$. Write $m(s)gm(s)^{-1} = g_1 m(s) g_2$ as in Tits' axiom (T3). Let $g', g_1', g_2' \in I'$ be such that $g \leftrightarrow_n g'$ and $g_i \leftrightarrow_ng_i', i=1,2$. Then $g' \in I' \backslash I' \cap m(s)' I' m(s)'^{-1}$ and $I_n' m(s)' g' m(s)'^{-1} I_n' = I_n' g_1' m(s)' g_2'I_n'$. 
\end{corollary}
\begin{proof}
    It is immediate from Proposition \ref{prop:T3}. 
\end{proof}
 \subsection{The main theorem}

 \begin{theorem}\label{thm:MainTheorem}
     Let $G$ be a connected, reductive group over $F$, $A$ a maximal $F$-split torus in $G$, $S$  a maximal $\bF$-split $F$-torus containing $A$, $T = Z_G(S)$. Let $n \geq 1$, let $e\geq n$ be as in Theorem \ref{MTCY}, and let $F'$ be at least $e$-close to $F$ with isomorphism of truncated data $\psi_e:\Tr_e(F) \rightarrow \Tr_e(F')$ and let $(G', A', S', T')$ be the corresponding objects over $F'$. Let $\al$ be an alcove in $ \CA(A,F)$ and $\al' = \CA_n(\al)$. Let $I$ be the Iwahori subgroup attached to $\al$ and let $I_n$ be the $n$-th congruence subgroup of $I$. For each $w \in W$, let $m(w) \in N_G(S)(F)$ and $m(w)' \in N_{G'}(S')(F')$ be such that $m(w) \leftrightarrow_n m(w)'$. There is a unique isomorphism of Hecke algebras $\zeta_n: \CH(G(F), I_n) \rightarrow \CH(G'(F'), I_n')$ such that
     \begin{enumerate}
         \item $\mathbbm{1}_{I_n m(s) I_n} \mapsto \mathbbm{1}_{I_n' m(s)' I_n'}, s \in \BS$,
\item $\mathbbm{1}_{I_n m(\tau) I_n} \mapsto \mathbbm{1}_{I_n' m(\tau)' I_n'},\; \tau \in \Omega_\al$,
\item $\mathbbm{1}_{I_n g I_n} \mapsto \mathbbm{1}_{I_n' g' I_n'}, g \in I, g' \in I', g\leftrightarrow_n g'$.
     \end{enumerate}
 \end{theorem}
 \begin{proof}
By Theorem \ref{thm:howe-tits}, we know that the Hecke algebra $\CH(G, I_n)$ is generated by the elements $\mathbbm{1}_{I_n m(s) I_n}, s \in \BS$, $\mathbbm{1}_{I_n m(\tau) I_n}, \tau \in \Omega_\al$, and $\mathbbm{1}_{I_n g I_n}, g \in I$. Define $\zeta_n$ on these elements according to $(1)$ - $(3)$ above. Let $ g \in G$. Then $g \in IwI$ for some $w \in W$. Write $w = s_{i_1} \cdots s_{i_n} \tau$ for $s_{i_k} \in \BS, 1 \leq k \leq n$, and $ \tau \in \Omega_\al$. Write $g = g_1 m(s_{i_1}) \cdots m(s_{i_n})m(\tau) g_2$ for $g_1, g_2 \in I$. Define $\zeta_n(\mathbbm{1}_{I_ngI_n}) = \mathbbm{1}_{I_n'g_1' m(s_{i_1})' \cdots m(s_{i_n})'m(\tau)' g_2'I_n'}$.  It is easy to see that $\zeta_n$ is well defined using Lemma \ref{lem:conjCLF} (cf. \cite[Theorem 3.13]{Gan15}). It is also clear that the map $\zeta_n$ respects relations $(A)$ - $(C)$ above using Theorem \ref{thm:KazNormalizers} and Corollary \ref{cor:T3}. Here we note that by Theorem \ref{thm:KazNormalizers}, $c_{m(\tau_1), m(\tau_2)} \leftrightarrow_n c_{m(\tau_1)', m(\tau_2)'}$, $c_{m(\tau), m(s)} \leftrightarrow_n c_{m(\tau)', m(s)'}$, $c_{m(s_1), m(s_2)} \leftrightarrow_n c_{m(s_1)', m(s_2)'}$ where $s_1, s_2 \in \BS$, $\tau, \tau_1, \tau_2 \in \Omega_\al$. This proves that $\zeta_n$ is an algebra isomorphism, finishing the proof of the theorem.

 \end{proof}
\section{Some applications}
Let $G$ be a connected, reductive group over $F$, $A$ a maximal $F$-split torus in $G$, $S$  a maximal $\bF$-split $F$-torus containing $A$, $T = Z_G(S)$. Let $n \geq 1$, let $e \geq n$ be as in Theorem \ref{MTCY}, and let $F'$ be at least $e$-close to $F$ and let $(G', A', S', T')$ be the corresponding objects over $F'$. Let $M = Z_G(A)$ and $M' = Z_{G'}(A')$. Let $\CM$ be the smooth affine $\fkO_F$-group scheme with generic fiber $M$ and with $\CM(\fkO_F) = M(F)_1$. Let $M_n = \Ker(\CM(\fkO_F) \rightarrow \CM(\fkO_F/\fkp_F^n)$. In \cite[Section 3]{Gan22} (also see \cite{Gan24A}), it was shown that the groups $M(F)/M_n$ and $M(F')/M_n'$ are isomorphic. However, this proof relied on the deep classification theorem that $M_\ad$ being anisotropic is necessarily of type $A$. In this section, we give a direct simple proof of this result as a consequence of Theorem \ref{thm:KazNormalizers}. Let $\x_0$ denote a special vertex in the closure of the alcove $\al = \bal^{\sigma}$ of the apartment $\CA(A,F)$. Let $K$ denote the parahoric subgroup of $G(F)$ attached to this special vertex. Let $\CK$ be the smooth affine $\fkO_F$-group scheme underlying $K$ and let $K_n = \Ker(\CK(\fkO_F) \rightarrow \CK(\fkO_F/\fkp_F^n))$.  Let $\x_0'$ denote the special vertex of $\CA(A',F')$ corresponding to $v$ (under the isomorphism $\CA_n: \CA(A, F)\rightarrow \CA(A', F')$) and $\CK', K', K_n'$ be the corresponding objects over $F'$. We show that the isomorphism $\psi_e:\Tr_e(F) \rightarrow \Tr_e(F')$ induces a natural vector space isomorphism $\Kaz_n: \CH(G(F), K_n) \rightarrow \CH(G(F'), K_n)$ and deduce that this is an algebra isomorphism as a consequence of Theorem \ref{thm:MainTheorem}.

Let $n \in N_G(S)(F)$. Then $A$ and $nAn^{-1}$ are both maximal $F$-split tori in $S$ and hence they are equal. This implies that $N_G(S)(F) \subset N_G(A)(F)$.

Using the functoriality property of the minimal congruent filtration, it is clear that $M_n$ is a normal subgroup of $N_G(A)(F)$. 


Note that $N_G(S)(F) \cap M_n = N_G(S)(F) \cap  M(F)_1 \cap M_n = N_G(S)(F) \cap K \cap M(F) \cap M_n = T(F)_1 \cap M_n = T_n$; the second and third equalities are consequences of \cite[Lemma 4.2.1 and Lemma 4.2.2]{HR10} respectively.  So we get an injective group homomorphism $\phi: N_G(S)(F)/T_n \rightarrow N_G(A)(F)/M_n$. We accordingly have $\phi': N_{G'}(S')(F')/T_n' \rightarrow N_{G'}(A')(F')/M_n'$.

\begin{proposition}\label{prop:KazhdanProp} For $w \in W$, fix a representative $m(w)\in N_G(S)(F) \subset N_G(A)(F)$ of $w$. Let $m(w)' \in N_{G'}(S')(F')$ be such that $(\phi \circ \CN_n)(m(w) \mod T_n) \leftrightarrow_n \phi'(m(w)' \mod T_n')$. 
Define $\bar \fkt:W \rightarrow N_G(A)(F)/M_n, w \rightarrow m(w) \mod M_n$. Define $\bar \fkt': W \rightarrow N_{G'}(A')(F')/M_n', w \rightarrow m(w)' \mod M_n$. Then 
\begin{enumerate}[(i)]
    \item with $\psi = Inn \circ \bar \fkt$ and $\psi' = Inn \circ \bar \fkt'$ from $W  \rightarrow Aut(M(F)_1/M_n)$ as set-theoretic maps, we have $\psi = \psi'$,
\item with $\chi, \chi': W \times W   \rightarrow M(F)_1/M_n$ given by $\chi(w_1,w_2) = \bar \fkt(w_1w_2)\bar \fkt(w_2)^{-1} \bar \fkt(w_1)^{-1}$ and $\chi'(w_1, w_2) = \bar \fkt'(w_1w_2)\bar \fkt'(\bw_2)^{-1} \bar\fkt'(w_1)^{-1}$, we have $\chi = \chi'$.
\end{enumerate}
    
\end{proposition}
 \begin{proof}
     Let $\bI$ be the Iwahori subgroup of $G(\bF)$ attached to a $\sigma$-stable alcove $\bal \subset \CA(S, \bF)$ and let $\bI'$ be the corresponding Iwahori subgroup of $G'(\bF')$.  Then \cite[Theorem 4.5]{Gan18}, gives us the $\sigma$-equivariant isomorphism  $\breve i_n: \bI/\bI_n \cong \bI'/\bI'_n$. Note that $\bI \cap M(F) = M(F)_1$ by \cite[Lemma 4.2.1]{HR10}. Similarly, $\bI_n \cap M(F) = M_n$. Further, by construction, the isomorphism $\breve i_n$ restricts to the isomorphism $\CM_n: M(F)_1/M_n \rightarrow M'(F')_1/M_n'$. Let $\bI_w$ be the Iwahori subgroup of $G(\bF)$ attached to the alcove $w \cdot \bal \subset \CA(S, \bF)$. Since $w \in W$, it follows that $w \cdot \bal$ is also $\sigma$-stable. Again by \cite[Lemma 4.2.1]{HR10}, we have $\bI_w \cap M(F) = M(F)_1$ and $\bI_{w,n} \cap M(F) = M_n$. To finish the proof of (i), it suffices to observe that the following diagram is commutative,
\[\begin{tikzcd}
\breve I/\breve I_n \arrow{r}{\breve i_n} \arrow{d}{Inn(m(w))}
&\breve I'/\breve I'_n\arrow{d}{Inn(m(w)')}\\
\breve I_w/\breve I_{w,n}\arrow{r}{\breve i_{w,m}} & \breve I_w'/\breve I'_{w,m}
\end{tikzcd}\]
but this is verified in Lemma \ref{lem:conjCLF}. (ii) is a direct consequence of Theorem \ref{thm:KazNormalizers}(2).
 \end{proof}
\begin{corollary}\label{cor:KazhdanCor}
    Consider the exact sequence
\[1 \rightarrow M(F)_1/M_n \rightarrow N_G(A)(F)/M_n \rightarrow W \rightarrow 1.\]The map $\CN^\dagger_n: N_G(A)(F)/M_n \rightarrow N_{G'}(A')(F')/M_n', m\bar \fkt(w) \mapsto m'\bar\fkt'(w')$ where $m \leftrightarrow_n m', w \in W,$ is a group isomorphism that makes the following diagram commute.
\[
\begin{tikzcd}
   1\arrow [r]& M(F)_1/M_n \arrow[d, "\CM_n"] \arrow[r, "i"] & N_G(A)(F)/M_n \arrow[d, "\CN^\dagger_n"] \arrow[r, "p"] & W \arrow[d, "\CW_n"] \arrow[r, " "] & 1 \\
   1\arrow [r]& M'(F')_1/M_n' \arrow[r, "i"] & N_{G'}(A')(F')/M'_n \arrow[r, "p'"] & W' \arrow [r] & 1
\end{tikzcd}
\]
\end{corollary}
\begin{proof}
    This is an immediate consequence of Proposition \ref{prop:KazhdanProp}. 
\end{proof}
\begin{corollary}\label{cor:Nmdag}
    The isomorphism $\CN_n^\dagger$ restricts to a group isomorphism $\CN_n^{\dagger\dagger}: M(F)/M_n \rightarrow M'(F')/M_n'$ that makes the following diagram commute. 
    \[
\begin{tikzcd}
   1\arrow [r]& M(F)_1/M_n \arrow[d, "\CM_n"] \arrow[r, "i"] & M(F)/M_n \arrow[d, "\CN^{\dagger\dagger}_n"] \arrow[r, "p"] & \Omega_M \arrow[d, "\CW_n"] \arrow[r, " "] & 1 \\
   1\arrow [r]& M'(F')_1/M_n' \arrow[r, "i"] &M'(F')/M'_n \arrow[r, "p'"] & \Omega_{M'} \arrow [r] & 1
\end{tikzcd}
\]
\end{corollary}
\begin{proof}
    Let $n \in N_G(A)(F)$. Then $n \in Z_G(A)(F)$ if and only if $p(n) \in \Omega_M \hookrightarrow W$. The commutativity of the right-hand square of Corollary \ref{cor:KazhdanCor} combined with the fact that $\CW_n$ maps $\Omega_M$ to $\Omega_{M'}$ implies the corollary. 
\end{proof}

As before, let $K$ be a special maximal parahoric subgroup corresponding to the point $\x_0$ contained in the closure of the alcove $\al$ that determines $I$. Let $\Omega_{M, +}$ be the set of dominant elements of $\Omega_{M}$ (see \cite[Section 5.2]{Ros}), that is, $\Omega_{M, +} = \{\lambda \in \Omega_{M}\;|\; \langle a, \lambda\rangle \geq 0 \; \forall \; a \in \Delta_0\}$. Note that this gives a set of representatives for $W(G,A) \backslash \Omega_M$. Using the Cartan decomposition \cite[Theorem 1.0.3]{HR10}, we see that $G(F) = \bigsqcup_{\lambda \in \Omega_{M,+}} K m(\lambda)K $ where $m(\lambda) \in M(F)$ is a representative of $\lambda$. 

Assume $F'$ is $e$-close to $F$. Let $m(\lambda)' \in M'(F')$ such that $\CN_n^{\dagger\dagger}(m(\lambda)) = m(\lambda)'$. Recall that Theorem \ref{PGCLFI} gives us an isomorphism $p_n:K/K_n \rightarrow K'/K_n'$. This allows us to construct a bijection of $\BC$-vector spaces \begin{align*}
    \Kaz_n: \CH(G(F), K_n) &\rightarrow \CH(G'(F'), K_n'), \\\vol(K_n, dg)^{-1}  \mathbbm{1}_{K_n k_1 m(\lambda)k_2 K_n} &\mapsto \vol(K_n', dg')^{-1} \mathbbm{1}_{K_n' k_1' m(\lambda)k_2' K_n'},
\end{align*} where $p_n(k_i \mod K_n) = k_i' \mod K_n', 1=1,2$. 
\begin{theorem}\label{thm:MainTheoremK} Let $m\geq 1$ and let $e \geq n$ as in Theorem \ref{PGCLFI}. Let $F$ and $F'$ be any two non-archimedean local fields that are $e$-close with isomorphism of truncated data $\psi_e:\Tr_e(F) \rightarrow \Tr_e(F')$. Then $I_n \subset K_n$ and $\zeta_n|_{\CH(G(F), K_n) }= \Kaz_n$. In particular, $\Kaz_n$ is an algebra isomorphism.
\end{theorem}
\begin{proof}
    Note that $I_n \subset K_n$, so $\CH(G, K_n)$ is a sub-algebra of $\CH(G, I_n)$. The key point is that, with $\zeta_n$ as in Theorem \ref{thm:MainTheorem}, $\zeta_n|_{\CH(G(F), K_n)} = \Kaz_n$. To see this, it suffices to observe that
    \begin{enumerate}
        \item $\zeta_n(\mathbbm{1}_{K_n m(\lambda)K_n}) \mapsto  \mathbbm{1}_{K_n'  m(\lambda)K_n'}$ for each $\lambda \in \Omega_{M,+}$
        \item $\zeta_n(\mathbbm{1}_{K_n k K_n} )\mapsto \mathbbm{1}_{K_n' k'K_n'},$ for all $k' \in K$.
    \end{enumerate}Both these claims follow from the commutativity of the diagram below,
    \[\begin{tikzcd}
N_G(S)(F)/T_n \arrow{r}{ \phi} \arrow{d}{\CN_n}
& N_G(A)(F)/M_n\arrow{d}{\CN_n^\dagger}\\
N_{G'}(S')(F')/T_n' \arrow{r}{\phi'} & N_{G'}(A')(F')/M_n'
\end{tikzcd}\]
and the fact that $\CN_n^{\dagger\dagger}$ is the restriction of $\CN_n^\dagger$ to $M(F)/M_n$. 
\end{proof}

\bibliographystyle{amsalpha}

\end{document}